\documentclass[pdflatex,sn-mathphys-num,iicol]{sn-jnl}

\usepackage{graphicx}%
\usepackage{multirow}%
\usepackage{amsmath,amssymb,amsfonts}%
\usepackage{amsthm}%
\usepackage{mathrsfs}%
\usepackage[title]{appendix}%
\usepackage{xcolor}%
\usepackage{textcomp}%
\usepackage{manyfoot}%
\usepackage{booktabs}%
\usepackage{algorithm}%
\usepackage{algorithmicx}%
\usepackage{algpseudocode}%
\usepackage{listings}%

\theoremstyle{thmstyleone}%
\newtheorem{theorem}{Theorem}
\newtheorem{lemma}{Lemma}
\newtheorem{proposition}[theorem]{Proposition}%
\newtheorem{corollary}{Corollary}

\theoremstyle{thmstyletwo}%
\newtheorem{remark}{Remark}%

\theoremstyle{thmstylethree}%
\newtheorem{assumption}{Assumption}
\begin{document}

\title[Prescribed Convergence and Stabilization]{Time-Dependent Exponents for Prescribed Convergence and Stabilization of Nonlinear Dynamical Systems}

\author[1,3]{\fnm{Victoria} \sur{Grushkovskaya}}\email{viktoriia.grushkovska@aau.at}

\author*[2,3]{\fnm{Alexander} \sur{Zuyev}}\email{zuyev@mpi-magdeburg.mpg.de}
\equalcont{These authors contributed equally to this work.}

\affil[1]{\orgdiv{Department of Mathematics}, \orgname{University of Klagenfurt}, \orgaddress{\street{Universitaetstr. 65--67}, \city{Klagenfurt}, \postcode{9020},  \country{Austria}}}

\affil*[2]{\orgname{Max Planck Institute for Dynamics of Complex Technical Systems}, \orgaddress{\street{Sandtorstr. 1}, \city{Magdeburg}, \postcode{39106}, \country{Germany}}}

\affil[3]{\orgdiv{Institute of Applied Mathematics \& Mechanics}, \orgname{National Academy of Sciences of Ukraine}}

\abstract{
A logarithmic framework for constructing dynamical systems with prescribed convergence rates of solutions is developed. The construction is based on a time-dependent exponent (TDE) that determines the convergence rate and generates the corresponding autonomous scalar differential equation. Different choices of this exponent lead to polynomial, stretched-exponential, exponential, hyperexponential, and finite-time convergence. Particular attention is paid to the relation between the growth of the exponent and the asymptotic behavior of solutions. In the context of nonlinear control,
the scalar dynamics under consideration are applied to feedback design as a comparison equation for a Lyapunov function or a sliding variable. The construction also allows the reaching times of several sliding variables to be synchronized by an appropriate choice of their scaling parameters. Numerical examples include a controlled Lorenz system, a double integrator, a nonlinear pendulum with matched disturbances, and an underactuated rigid body controlled by two torques.}

\keywords{Prescribed convergence rates, Hyperexponential convergence, Finite-time convergence, Nonlinear stabilization, Sliding mode control}

\maketitle

\section{Introduction}
The convergence rate of trajectories to an equilibrium of a dynamical system is an important characteristic of its transient behavior and plays a fundamental role in control design. Asymptotic stability, as a qualitative characteristics, guarantees convergence to an equilibrium without specifying how rapidly this convergence takes place, whereas exponential stability provides a uniform exponential decay estimate. In many control problems, however, faster convergence of the trajectories or an explicit bound on the convergence time is desirable. This has motivated the development of different notions of accelerated convergence and corresponding stabilization methods.

Finite-time stability guarantees that the equilibrium is reached in a finite settling time, which generally depends on the initial condition~\cite{korobov1980general,BhatBernstein2000}. Fixed-time stability strengthens this property by requiring the settling times to admit a uniform bound independent of the initial condition within a given set~\cite{Polyakov2012}. Predefined-time stability further allows a uniform upper bound on the settling time to be selected through the parameters of the system~\cite{SanchezTorresEtAl2018,JimenezRodriguezEtAl2020}. These concepts have led to a variety of Lyapunov-based and homogeneous methods for finite- and fixed-time stability and stabilization~\cite{PolyakovEfimovPerruquetti2015,ZimenkoPolyakovEfimovPerruquetti2020,LopezRamirezEtAl2018}. Prescribed-time stabilization, where convergence is required within a time selected by the designer, has also received considerable attention in nonlinear control~\cite{ZhouShi2021}.

Another direction concerns asymptotic convergence faster than the conventional exponential rate. Hyperexponential convergence provides asymptotic decay faster than exponential and has recently been studied using explicit and implicit Lyapunov functions together with corresponding stabilization methods~\cite{WangZimenkoEfimovPolyakov2024,ZimenkoEfimovPolyakov2025,labbadi2026hyperexponential}. Such convergence is of particular interest because accelerated asymptotic behavior can be obtained without requiring the state to reach the equilibrium in finite time. Together with polynomial, exponential, finite-time, fixed-time, and predefined-time convergence, these developments provide a broad range of possibilities for specifying the transient behavior of dynamical and control systems.

Although these convergence properties are closely related, they are usually described and constructed using different conditions on the system dynamics or on a Lyapunov function. This raises a natural question of whether different convergence laws can be described within a common class of autonomous systems and, moreover, whether a system can be constructed directly from a prescribed convergence profile. In other words, rather than determining the convergence rate generated by a given dynamical system, one may start from the desired convergence behavior and ask for autonomous dynamics that implement it.

In this paper, we develop a general logarithmic framework for this purpose. We consider the class of scalar autonomous systems
$
\dot v=-v g(\ln(r/v))
$ in Section~\ref{sec_unified}
and show that their convergence behavior can be prescribed through an appropriate choice of a strictly increasing function~$\phi$, referred to as the time-dependent exponent (TDE).
In particular, choosing
$
g(s)=\phi'(\phi^{-1}(s))
$
gives an explicit solution whose decay is determined directly by~$\phi$. This establishes a simple correspondence between the growth of~$\phi$ and the convergence rate of the resulting autonomous system.

The same construction describes a broad range of asymptotic convergence laws in Subsection~\ref{sec_prescribed}. Logarithmic and linear growth of~$\phi$ generate polynomial and exponential convergence, respectively, while faster growth gives power-type hyperexponential, double-exponential, and iterated-exponential convergence. Other choices produce stretched-exponential and related intermediate decay rates. Thus, these convergence classes can be obtained from the same autonomous scalar structure by changing only the TDE function~$\phi$.

Finite-time convergence is obtained in Subsection~\ref{sec_finite} within the same construction by allowing~$\phi$ to diverge at a prescribed finite time~$T_\phi$. In this case, the inverse function~$\phi^{-1}$ gives an explicit expression for the settling time of each solution. Moreover, on the prescribed set of initial conditions, the supremum of the settling times is exactly~$T_\phi$. Hence, the same logarithmic construction covers both asymptotic and finite-time convergence and allows the least uniform settling-time bound to be selected directly. Different choices of~$\phi$ with the same blow-up time can then produce different transient convergence behaviors while preserving the same least uniform settling-time bound.

The proposed construction is related to some other approaches to accelerated convergence, but provides a different parametrization of the corresponding scalar dynamics. In particular, recent Lyapunov characterizations of hyperexponential convergence employ state-dependent decay gains that become unbounded as the Lyapunov function approaches zero~\cite{ZimenkoEfimovPolyakov2025}. The logarithmic change of variables used here provides a direct connection with this class of inequalities. A related connection arises with the predefined-time framework of~\cite{SanchezTorresEtAl2018,JimenezRodriguezEtAl2020}, where a normalized transformation of the Lyapunov function is used to obtain a prescribed uniform settling-time bound. We show in Subsection~\ref{sec_relation} that the corresponding scalar dynamics can be expressed in the logarithmic form considered here and derive an explicit relation between the two parametrizations. At the same time, the present construction applies to asymptotic and finite-time convergence within the same structure.

We then show in Sections~\ref{sec_stabilization}--\ref{sec_sliding} how the proposed scalar dynamics can be incorporated into control design.
In Section~\ref{sec_stabilization},
we consider control-affine systems for which the prescribed Lyapunov dynamics can be imposed directly whenever
controlled term of the corresponding time derivative does not vanish outside of the equilibrium.
In Section~\ref{sec_sliding}, the same scalar construction is used to design generalized sliding mode reaching laws. In this case, the function~$\phi$ determines the convergence of the sliding variable during the reaching phase, whereas the reduced-order dynamics are determined independently through the choice of the sliding manifold. Classical exponential, constant-rate, and power-type finite-time convergence laws are recovered as particular cases, while other choices generate hyperexponential and fixed-time behaviors.
Finally, the conclusions and future perspectives are outlined in Section~\ref{sec_conclusion}.

\subsection{Notations and Definitions}
Throughout the paper, $\mathbb{R}_{>0}$ and $\mathbb{R}_{\ge0}$ denote the sets of positive and nonnegative real numbers, respectively, and $\mathbb{N}_0=\{0,1,2,\ldots\}$ denotes the set of nonnegative integers. For $x\in\mathbb{R}^n$, $\|x\|$ denotes its Euclidean norm. For $\delta>0$, $B_\delta(x)$ and $\overline{B}_\delta(x)$ denote the open and closed balls of radius $\delta$ centered at $x$, respectively.
\\
For two nonnegative functions $f$ and $g$, we write
$
f(t)\asymp g(t)
$
as $t\to\infty$ if there exist constants $c_1,c_2>0$ and $T>0$ such that
$
c_1g(t)\le f(t)\le c_2g(t),
\quad
t\ge T.
$
\\
We use the notations
$
\exp^{(1)}(x)=e^x
$
and
$
\exp^{(k)}(x)=e^{\exp^{(k-1)}(x)}
$
for $k\ge2$, while
$
\ln^{(0)}(s)=s
$
and
$
\ln^{(j)}(s)=\ln(\ln^{(j-1)}(s))
$
for $j\ge1$.

\section{A Unified Framework for Prescribed Convergence Rates}
\label{sec_unified}

In this section, we develop a general logarithmic framework for generating convergence rates. Although it serves as the basis for the control design presented in the subsequent section, the framework is also of independent interest. It provides a unified description of autonomous scalar systems with prescribed convergence behavior, including polynomial, exponential, finite-time, hyperexponential, and iterated-exponential convergence. The main result of this section establishes that all these convergence laws can be realized within a common class of autonomous nonlinear systems and provides explicit closed-form expressions for their solutions.

\subsection{Class of Systems}

Consider the class of autonomous scalar systems
\begin{equation}
\dot v=-v\,g\left(\ln\frac{r}{v}\right),\quad 0<v<r,
\label{gen_eq}
\end{equation}
where $r>0$ is a constant and $g:\mathbb R_{>0}\to \mathbb R_{>0}$ is a
continuous function.
We will characterize the behavior of solutions of system~\eqref{gen_eq} of the form $v(t)=r e^{-\phi(t+c)}$, where $\phi:[0,T_\phi)\to{\mathbb R}_{\ge 0}$ is a given continuous strictly increasing function satisfying $\phi(0)=0$. We refer to such functions $\phi$ as time-dependent exponent (TDE) functions. The first lemma establishes the relationship between $g$ and $\phi$ for the case $T_\phi=+\infty$.
\begin{lemma}
\label{thm_g}
Let $\phi: \mathbb R_{\ge 0}\to \mathbb R_{\ge 0}$
be a continuous function satisfying
$\phi(0)=0$,  $\phi \in C^1\left(\mathbb R_{> 0}\right)$, $\phi'(t)>0$ for all $t>0$, and $\phi(t)\to+\infty$ as $t\to+\infty$. Define
\begin{equation}
g(s)=\phi'\left(\phi^{-1}(s)\right),\quad s > 0.
\label{form_g}
\end{equation}
Then, for every initial condition $v(0){=}v_0\in(0,r)$,
system~\eqref{gen_eq}
has a unique global forward solution given~by
\begin{equation}
v(t)=r e^{-\phi(t+\mu_0)},\quad
\mu_0=\phi^{-1}\left(\ln\frac{r}{v_0}\right).
\label{general_solution}
\end{equation}
Moreover, $v(t)\to 0$ as $t\to +\infty$.
\end{lemma}

\begin{proof}
Introduce the change of variable $y=\ln(r/v)$, or equivalently
$v=r e^{-y}$. Since $0<v<r$, one has $y>0$, and system~\eqref{gen_eq}
becomes $\dot y=g(y)$. Let $z=\phi^{-1}(y)$. Since $y>0$, the
assumptions on $\phi$ imply that $\phi'(z)>0$, and therefore
$\phi'(z)\dot z=\dot y=g(\phi(z))=\phi'(z).
$
Thus, $\dot z=1$ and $z(t)=t+\mu_0$, where
$\mu_0=\phi^{-1}(\ln(r/v_0))$. Therefore,
$y(t)=\phi(t+\mu_0)$, and every solution $v(t)$ of~\eqref{gen_eq} with the given initial condition has the form $v(t)=r e^{-y(t)}$, which proves uniqueness and yields~\eqref{general_solution}.
\end{proof}

\begin{remark}
Define $\rho(t)=r e^{-\phi(t)}$. Since $\phi$ is strictly increasing,
$\rho$ is strictly decreasing, and
$\rho^{-1}(v)=\phi^{-1}(\ln(r/v))$ for $v\in(0,r)$. Hence, the
solution~\eqref{general_solution} can equivalently be written as
$$v(t)=\rho\left(t+\rho^{-1}(v_0)\right).
$$
Thus, for a fixed TDE function $\phi$, all solutions have the
same profile and differ only by a shift of the time variable.
\end{remark}
\begin{remark}
The same construction applies to a continuously differentiable function $\phi:\mathbb R\to(s_*,\infty)$ satisfying $\phi'(t)>0$ for all $t\in\mathbb R$, $\phi(t)\to s_*$ as $t\to-\infty$, and $\phi(t)\to+\infty$ as $t\to+\infty$, where $s_*\geq0$. In this case, the function $g$ in~\eqref{form_g} is defined for $s>s_*$, and the solution~\eqref{general_solution} holds for every $v_0\in(0,r e^{-s_*})$, with $\mu_0\in\mathbb R$. The asymptotic convergence rates are characterized by the growth of $\phi$ as $t\to+\infty$ in the same way.
\end{remark}

In the following subsections, we characterize choices of $\phi$ and
the corresponding functions $g$ that generate asymptotic convergence
with prescribed decay rates, and also finite-time convergence with
prescribed settling times. In the rest of the paper,
system~\eqref{gen_eq} is extended to the origin by setting $\dot v=0$
at $v=0$ whenever its right-hand side admits such a continuous extension.
Since $v=r e^{-s}$ with $s=\ln(r/v)$, this extendability condition is equivalent to
\begin{equation}
\lim_{s\to\infty}e^{-s}g(s)=0.
\label{eg}
\end{equation}

\subsection{Prescribed Asymptotic Convergence Rates}
\label{sec_prescribed}

Using Lemma~\ref{thm_g}, one can construct systems exhibiting a broad range of asymptotic behaviors through an appropriate choice of the function $\phi$. The following theorem establishes asymptotic convergence and shows how the proposed framework recovers several classical and non-classical decay rates.
\begin{theorem}[Asymptotic Convergence]
\label{thm_as_decay}
Consider system~\eqref{gen_eq}, where $g$ is given by~\eqref{form_g} for some function $\phi$ satisfying the assumptions of Lemma~\ref{thm_g}. Then, for every initial condition $v(0)=v_0\in(0,r)$, the solution $v(t)$ of~\eqref{gen_eq} converges to zero as $t\to\infty$. Moreover, the following asymptotic growth properties of $\phi$ determine the corresponding convergence rates:
\begin{enumerate}
\item \emph{Polynomial convergence.} If $\phi(t)=\alpha\ln t+O(1)$ as $t\to\infty$, where $\alpha>0$, then $v(t)\asymp t^{-\alpha}$ as $t\to\infty$.
\item \emph{Stretched-exponential convergence.} If $\phi(t)=\lambda t^k+o(t^k)$ as $t\to\infty$, where $\lambda>0$ and $0<k<1$, then $v(t)=e^{-\lambda t^k+o(t^k)}$ as $t\to\infty$.
\item \emph{Exponential convergence.} If $\phi(t)=\lambda t+O(1)$ as $t\to\infty$, where $\lambda>0$, then $v(t)\asymp e^{-\lambda t}$ as $t\to\infty$.
\item \emph{Power-type hyperexponential convergence.} If $\phi(t)=\lambda t^k+o(t^k)$ as $t\to\infty$, where $\lambda>0$ and $k>1$, then $v(t)=e^{-\lambda t^k+o(t^k)}$ as $t\to\infty$.
\item \emph{Iterated-exponential convergence.} If $\ln^{(m)}\phi(t)=\lambda t+O(1)$ as $t\to\infty$ for some integer $m\geq1$, where $\lambda>0$, then
\begin{equation}
v(t)=r e^{-\exp^{(m)}(\lambda t+O(1))}
\quad\text{as }t\to\infty.
\label{iterated_rate}
\end{equation}
\end{enumerate}
\end{theorem}

\begin{proof}
By Lemma~\ref{thm_g}, the solution $v(t)$ of system~\eqref{gen_eq} corresponding to $v_0\in(0,r)$ is given by~\eqref{general_solution}. Since $\phi(t)\to\infty$ as $t\to\infty$, it follows immediately that $v(t)\to0$.
It remains to determine the corresponding decay rates. Since $\mu_0$ is constant in~\eqref{general_solution}, replacing $t$ by $t+\mu_0$ preserves the asymptotic relations in the statement of the theorem. Thus, in the polynomial case, $\phi(t+\mu_0)=\alpha\ln t+O(1)$, which gives $v(t)\asymp t^{-\alpha}$. If $\phi(t+\mu_0)=\lambda t^k+o(t^k)$ with $0<k<1$, then $v(t)=e^{-\lambda t^k+o(t^k)}$, which gives stretched-exponential convergence. Similarly, $\phi(t+\mu_0)=\lambda t+O(1)$ yields $v(t)\asymp e^{-\lambda t}$, whereas $\phi(t+\mu_0)=\lambda t^k+o(t^k)$ with $k>1$ yields $v(t)=e^{-\lambda t^k+o(t^k)}$, corresponding to power-type hyperexponential convergence.

Finally, if $\ln^{(m)}\phi(t)=\lambda t+O(1)$, then $\ln^{(m)}\phi(t+\mu_0)=\lambda(t+\mu_0)+O(1)=\lambda t+O(1)$. Hence, $\phi(t+\mu_0)=\exp^{(m)}(\lambda t+O(1))$, and substitution into~\eqref{general_solution} gives~\eqref{iterated_rate}.
\end{proof}
As an application of Theorem~\ref{thm_as_decay}, the following corollary shows that several classical and non-classical convergence laws can be unified within a single parametric family of systems.

\begin{corollary}\label{cor_ln}
Consider
\begin{equation}
\dot v=-\lambda v^\alpha\left(\ln\frac{r}{v}\right)^\beta\prod_{j=1}^{m}\ln^{(j)}\left(\ln\frac{r}{v}\right),
\label{family}
\end{equation}
where $\lambda>0$, $\alpha,\beta\in\mathbb R$, $m\in\mathbb N_0$, and the empty product is interpreted as one. Then system~\eqref{family} is represented in the form~\eqref{gen_eq}, with $g$ given by~\eqref{form_g},
and
the following properties hold:

\begin{enumerate}
\item  \emph{Polynomial convergence.} If $\alpha>1$, $\beta=0$, and $m=0$, then $\phi(t)=(\alpha-1)^{-1}\ln(1+\lambda(\alpha-1)r^{\alpha-1}t)$ in~\eqref{form_g}, and for every $v_0\in(0,r)$,
$$
v(t)=\left(v_0^{1-\alpha}+\lambda(\alpha-1)t\right)^{-\frac{1}{\alpha-1}}.
$$

\item  \emph{Stretched-exponential convergence.} If $\alpha=1$, $\beta<0$, and $m=0$, then $\phi(t)=((1-\beta)\lambda t)^{1/(1-\beta)}$ in~\eqref{form_g}, and for every $v_0\in(0,r)$,
$$
v(t)=r e^{-\left((1-\beta)\lambda t+\left(\ln\frac{r}{v_0}\right)^{1-\beta}\right)^{\frac{1}{1-\beta}}}.
$$

\item  \emph{Exponential convergence.} If $\alpha=1$, $\beta=0$, and $m=0$, then $\phi(t)=\lambda t$  in~\eqref{form_g}, and for every $v_0\in(0,r)$, $$v(t)=v_0e^{-\lambda t}.$$

\item  \emph{Power-type hyperexponential convergence.} If $\alpha=1$, $\beta\in(0,1)$, and $m=0$, then $\phi(t)=((1-\beta)\lambda t)^{1/(1-\beta)}$ in~\eqref{form_g}, and for every $v_0\in(0,r)$,
$$
v(t)=r e^{-\left((1-\beta)\lambda t+\left(\ln\frac{r}{v_0}\right)^{1-\beta}\right)^{\frac{1}{1-\beta}}}.
$$

\item  \emph{Double-exponential convergence.} If $\alpha=1$, $\beta=1$, and $m=0$, then $\phi(t)=e^{\lambda t}$ in~\eqref{form_g}, and for every $v_0\in(0,r)$,
$$
v(t)=r\left(\frac{v_0}{r}\right)^{e^{\lambda t}}.
$$

\item  \emph{Iterated-exponential convergence.} If $\alpha=1$, $\beta=1$, $m\geq1$, and $v_0\in(0,r e^{-\exp^{(m-1)}(1)})$, then $\phi(t)=\exp^{(m+1)}(\lambda t)$ in~\eqref{form_g}, and
$$
v(t)=r e^{-\exp^{(m+1)}(\lambda t+\lambda\mu_m)},
$$
where $\mu_m=\lambda^{-1}\ln^{(m+1)}(\ln(r/v_0))$.
\end{enumerate}
\end{corollary}

\begin{proof}
In each case, the stated TDE function $\phi$ generates the right-hand side of system~\eqref{gen_eq} through~\eqref{form_g}, and the corresponding solution representation for $v(t)$ follows from Lemma~\ref{thm_g}. The convergence classifications then follow from Theorem~\ref{thm_as_decay}.
\end{proof}

\begin{remark}
The restriction on the initial condition in case 6. results from the domains of the iterated logarithms in~\eqref{family} and becomes more restrictive as $m$ increases. This limitation is not intrinsic to iterated-exponential convergence and can be removed by modifying the TDE function while preserving the same asymptotic class.

For example, let $\phi_1(t)=e^{\lambda t}$ and define recursively
$$
\phi_m(t)=e^{\phi_{m-1}(t)}-1,\quad m\geq2.
$$
Each $\phi_m$ is strictly increasing on $\mathbb R$ and has range $(0,\infty)$. The corresponding functions defined by~\eqref{form_g} satisfy $g_1(s)=\lambda s$ and
$$
g_m(s)=(1+s)g_{m-1}\left(\ln(1+s)\right),\quad m\geq2.
$$
Hence, the solutions of the associated system~\eqref{gen_eq} are well defined for every $v_0\in(0,r)$:
$$
v(t)=r e^{-\phi_m(t+\mu_m)},\quad
\mu_m=\phi_m^{-1}\left(\ln\frac{r}{v_0}\right).
$$
Moreover, $\ln^{(m)}\phi_m(t)=\lambda t+o(1)$ as $t\to\infty$. Therefore,
$$
\ln^{(m)}\left(\ln\frac{r}{v(t)}\right)
=
\lambda t+\lambda\mu_m+o(1)
=
\lambda t+O(1),
$$
and, therefore,
$
v(t)=r e^{-\exp^{(m)}(\lambda t+O(1))}
\quad\text{as }t\to\infty.
$
Thus, the modified family preserves the $m$-th order iterated-exponential convergence class while allowing every initial condition $v_0\in(0,r)$.
\end{remark}

\begin{remark}
The polynomial convergence conditions in case 1 have been known in the theory of critical cases of stability,
where the linear approximation of a dynamical system is marginally stable and asymptotic stability is essentially ensured by nonlinear terms (see, e.g.,~\cite{grushkovskaya2013asymptotic} and the references therein).
The power-type comparison equation for the Lyapunov function considered in~\cite{grushkovskaya2013asymptotic} is naturally contained in the class of generating systems~\eqref{family} under the assumptions of Corollary~\ref{cor_ln}, case 1.
\end{remark}

The asymptotic classes in Theorem~\ref{thm_as_decay} and the explicit constructions in Corollary~\ref{cor_ln} are representative rather than exhaustive. The convergence behavior of~\eqref{gen_eq} is determined by the choice of the TDE function $\phi$, so other asymptotic rates can be generated within the same framework.
For example, choosing
$
\phi(t)=\alpha\ln\ln(e+t)$, $\alpha>0$
yields
$$
v(t)\sim r(\ln t)^{-\alpha}\quad\text{as }t\to\infty,
$$
which gives a logarithmic convergence rate slower than any polynomial rate. In contrast, the choice $\phi(t)=\ln^2(1+t)$ gives
$
v(t)\sim r e^{-\ln^2 t}\quad\text{as }t\to\infty,
$
which is faster than any polynomial rate but slower than stretched-exponential convergence. These examples further illustrate that the convergence classes identified above do not exhaust the rates generated by the proposed construction.

\begin{figure}[t]
    \centering
    \includegraphics[width=1\linewidth]{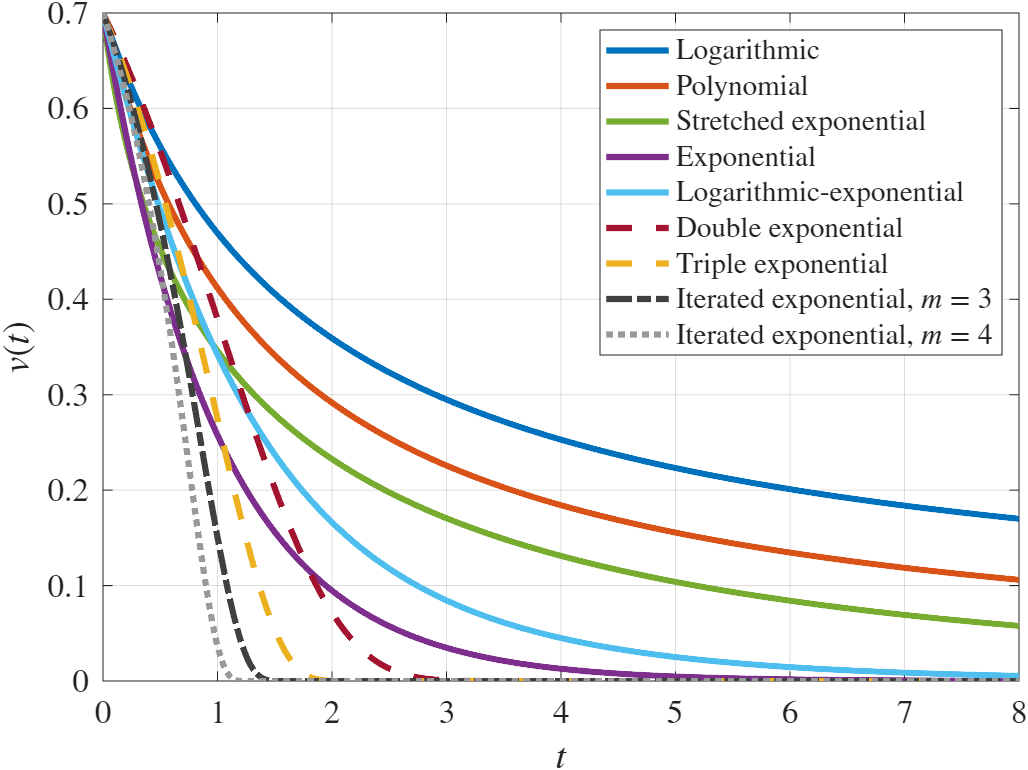}
 \caption{Numerical solutions of system~\eqref{gen_eq} for $r=1$, $v_0=0.7$, and $\lambda=1$, corresponding to
$g(s)=2\exp(-s/2-e^{s/2})$ (logarithmic, $v(t)\sim(\ln t)^{-2}$),
$g(s)=\lambda e^{-s}$ (polynomial, $v(t)\asymp 1/t$),
$g(s)=\lambda/(2s)$ (stretched-exponential, $v(t)=e^{-\sqrt{t}+o(\sqrt{t})}$),
$g(s)=\lambda$ (exponential, $v(t)\asymp e^{-t}$),
$g(s)=2\sqrt{s}\,e^{-\sqrt{s}}$ (logarithmic-exponential, $v(t)\sim e^{-\ln^2 t}$),
$g(s)=\lambda s$ (double exponential), and
$
g_m(s)=\lambda\left(\prod_{k=0}^{m-2}(1+L_k(s))\right)L_{m-1}(s),
$
for $m=2,3,4$, where $L_0(s)=s$ and $L_{k+1}(s)=\ln(1+L_k(s))$, corresponding to triple and higher-order iterated-exponential convergence, respectively.}
    \label{fig_as}
\end{figure}

Figure~\ref{fig_as} shows representative trajectories of system~\eqref{gen_eq}
for several choices of $\phi$, all starting from the same initial condition, and illustrates the resulting range of asymptotic convergence behaviors.

\subsection{Prescribed Finite- and Fixed-Time Convergence}
\label{sec_finite}

While the previous theorem concerns asymptotic convergence and covers a range of rates from polynomial and stretched-exponential to exponential and hyperexponential convergence, the same construction also yields finite- and fixed-time convergence by allowing the TDE function $\phi$ to diverge at a prescribed finite time.
 Recall that finite-time convergence means that each trajectory reaches the origin in a finite settling time that may depend on the initial condition, whereas fixed-time convergence additionally requires the settling times to admit a uniform upper bound independent of the initial condition~\cite{BhatBernstein2000,Polyakov2012}. The following theorem shows that the blow-up time of $\phi$ determines both the settling time of each trajectory and the least uniform settling-time bound over the prescribed domain.

\begin{theorem}[Finite- and Fixed-Time Convergence]
\label{thm_ft_decay}
Given $T_\phi>0$, let $\phi\in C^1([0,T_\phi);{\mathbb R}_{\ge 0})$ be strictly increasing, satisfy $\phi(0)=0$ and $\lim_{t \uparrow  T_\phi}\phi(t)=\infty$, and suppose that $\phi'(t)>0$ for $t\in[0,T_\phi)$. Let $g$ be defined by~\eqref{form_g}, extended to $s=0$ by setting $g(0)=\phi'(0)$, and satisfy condition~\eqref{eg}. Then every solution of system~\eqref{gen_eq} with initial condition $v(0)=v_0\in[0,r]$ reaches the origin in finite time. Its settling time satisfies $T(0)=0$, $T(r)=T_\phi$, and
\begin{equation}
T(v_0)=T_\phi-\phi^{-1}\left(\ln\frac{r}{v_0}\right)\in(0,T_\phi),\quad v_0\in(0,r).
\label{settling_time}
\end{equation}
Moreover, $\sup_{v_0\in[0,r]}T(v_0)=T_\phi$. 
\end{theorem}

\begin{proof}
Let $v_0\in(0,r]$ and define $\tau_0=\phi^{-1}(\ln(r/v_0))$. Since $\phi$ is continuous and strictly increasing, with range $[0,\infty)$, one has $\tau_0\in[0,T_\phi)$. Applying the logarithmic transformation $y=\ln(r/v)$ used in Lemma~\ref{thm_g} gives $\dot y=g(y)$. With $y=\phi(z)$ and~\eqref{form_g}, one obtains $\dot z=1$, and therefore
$$
v(t)=r e^{-\phi(t+\tau_0)},\quad 0\leq t<T_\phi-\tau_0.
$$
Since $\phi(t+\tau_0)\to\infty$ as $t\uparrow T_\phi-\tau_0$, it follows that $v(t)\to0$. Thus, the settling time is given by~\eqref{settling_time} for $v_0\in(0,r)$. If $v_0=r$, then $\tau_0=0$ and $T(r)=T_\phi$, whereas the solution starting from $v_0=0$ remains at the origin, so $T(0)=0$.

Since $\phi^{-1}(\ln(r/v_0))>0$ for $v_0\in(0,r)$, one has $T(v_0)<T_\phi$, while $T(r)=T_\phi$. This implies that $\sup_{v_0\in[0,r]}T(v_0)=T_\phi$, and no smaller uniform settling-time bound is possible on $[0,r]$. Finally, condition~\eqref{eg} ensures that the right-hand side of~\eqref{gen_eq} admits a continuous extension to the origin. The solution $v(t)$ is therefore continued after reaching zero by setting $v(t)=0$ for $t\geq T(v_0)$. Since the right-hand side of~\eqref{gen_eq} is strictly negative for $v\in(0,r]$ and vanishes at $v=0$, a solution reaching the origin cannot leave it, and hence this forward continuation is unique.

\end{proof}

Theorem~\ref{thm_ft_decay} provides a systematic procedure for constructing finite- and fixed-time convergent systems with a prescribed settling-time bound. Different choices of the TDE function $\phi$ generate different transient behaviors while preserving the same least uniform settling-time bound $T_\phi$. The following corollary illustrates finite-time convergence for the family of systems~\eqref{family} and distinguishes between a fixed-time case with a prescribed uniform settling-time bound and a finite-time case whose settling times are not uniformly bounded.

\begin{corollary}
\label{cor_ft}
Assume that $\lambda>0$ and $m=0$ in system~\eqref{family}. The following properties hold:

\begin{itemize}
\item[(a)] \emph{Finite- and fixed-time convergence.} If $\alpha\in (0,1)$ and $\beta=0$, then equation~\eqref{family} takes the form~\eqref{gen_eq}, with $g$ defined by~\eqref{form_g} and
$$
\begin{aligned}
\phi(t)&=\frac{1}{\alpha-1}\ln\left(1-\lambda(1-\alpha)r^{\alpha-1}t\right), t\in [0,T_\phi),\\
T_\phi&= \tfrac{r^{1-\alpha}}{\lambda(1-\alpha)}.
\end{aligned}
$$
For every $v_0\in(0,r]$, the solution of~\eqref{family} is
$$
v(t)=\left(v_0^{1-\alpha}-\lambda(1-\alpha)t\right)^{\frac{1}{1-\alpha}},\, t\in [0,T(v_0)),
$$
where $T(v_0)=v_0^{1-\alpha}/(\lambda(1-\alpha))$, and $v(t)=0$ for $t\geq T(v_0)$. Together with $T(0)=0$, this gives $
\sup_{v_0\in[0,r]}T(v_0)=T_\phi
$.
Hence, the origin is fixed-time convergent for initial conditions $v_0\in [0,r]$, with least uniform settling-time bound $T_\phi$.

\item[(b)] \emph{Finite-time convergence without a uniform settling-time bound.} If $\alpha=1$ and $\beta>1$, then, for every $v_0\in(0,r)$, the solution of~\eqref{family} is
$$
v(t)=r e^{-\left(\left(\ln\frac{r}{v_0}\right)^{1-\beta}-\lambda(\beta-1)t\right)^{-\frac{1}{\beta-1}}}, t\in [0,T(v_0)),
$$
where $T(v_0)=(\ln(r/v_0))^{1-\beta}/(\lambda(\beta-1))$, and $v(t)=0$ for $t\geq T(v_0)$. In this case, $T(v_0)\to\infty$ as $v_0\uparrow r$, and therefore the settling times are not uniformly bounded for $v_0\in(0,r)$.
\end{itemize}
\end{corollary}

\begin{proof}
For item~(a), the stated TDE function $\phi$ satisfies the assumptions of Theorem~\ref{thm_ft_decay}, and substitution into the settling-time formula~\eqref{settling_time} gives the stated expression for $T(v_0)$. Since $T(v_0)$ is continuous and increasing on $[0,r]$ and $T(r)=T_\phi$, the least uniform settling-time bound is $T_\phi$.

For item~(b), introducing $y=\ln(r/v)$ transforms equation~\eqref{family}  into $\dot y=\lambda y^\beta$. For $\beta>1$, integration gives
$$y(t)=(y_0^{1-\beta}-\lambda(\beta-1)t)^{-1/(\beta-1)},
t\in [0,T(v_0)),
$$ where $y_0=\ln(r/v_0)$ and
$$
T(v_0) = y_0^{1-\beta}/(\lambda(\beta-1)).
$$
Thus, $y(t)\to\infty$ as $t\uparrow  T(v_0)$, and consequently $v(t)\to0$ as $t\uparrow T(v_0)$. Since $T(v_0)\to\infty$ as $v_0\uparrow r$, no finite uniform settling-time bound exists on~$(0,r)$.
\end{proof}

The above corollary illustrates that finite-time convergence may occur with or without a uniform settling-time bound, depending on the choice of the function $g$. Thus, the proposed framework provides a systematic way of constructing a broad class of finite-time and fixed-time convergent systems with explicitly computable settling times.
\begin{figure*}[t]
    \centering
    \includegraphics[width=0.49\linewidth]{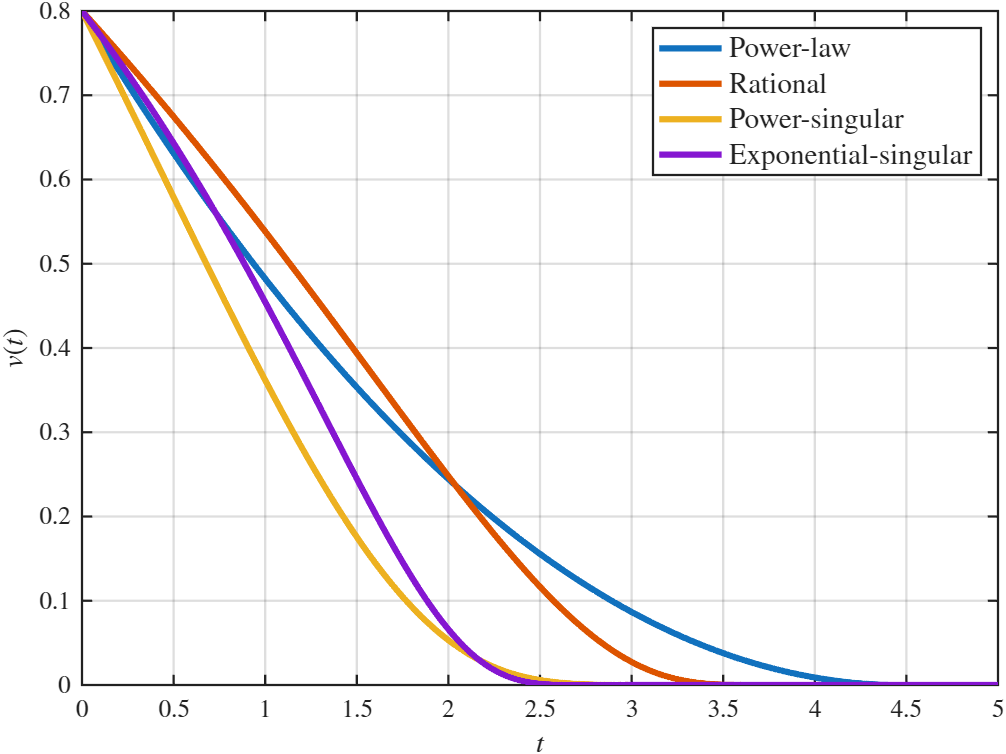}\hfill     \includegraphics[width=0.49\linewidth]{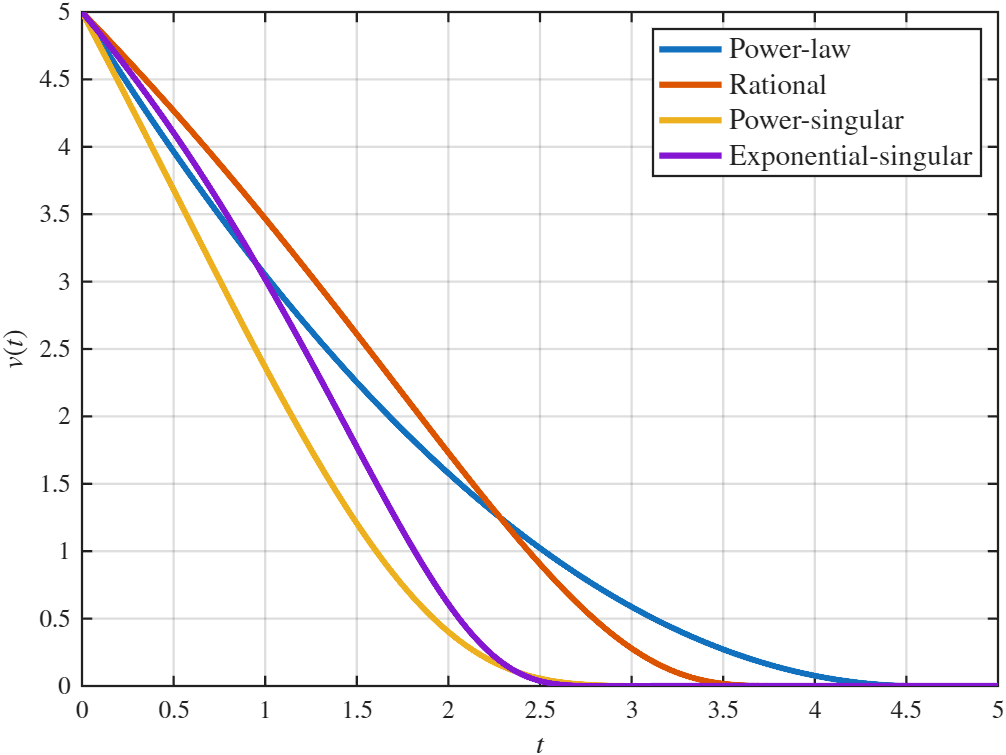}
   \caption{Numerical solutions of~\eqref{gen_eq} corresponding to
$g(s)=e^{(1-\alpha)s}/((1-\alpha)T_\phi)$
(power-law finite-time convergence,
$v(t)=(v_0^{1-\alpha}-r^{1-\alpha}t/T_\phi)^{1/(1-\alpha)}$),
$g(s)=(1+s)^2/T_\phi$
(rational finite-time realization,
$v(t)=re^{1-((1+\ln(r/v_0))^{-1}-t/T_\phi)^{-1}}$),
$g(s)=q(1+s)^{1+1/q}/T_\phi$
(power-singular finite-time realization,
$v(t)=re^{1-((1+\ln(r/v_0))^{-1/q}-t/T_\phi)^{-q}}$),
and
$g(s)=(1+s)(1+\ln(1+s))^2/T_\phi$
(exponential-singular finite-time realization,
$v(t)=re^{1-e^{((1+\ln(1+\ln(r/v_0)))^{-1}-t/T_\phi)^{-1}-1}}$).
The explicit solution formulas hold before the corresponding settling times, and $v(t)=0$ thereafter.
Left: $v_0=0.8$, $r=0.9$; right: $v_0=5$, $r=6$.
In both cases, $T_\phi=5$, $\alpha=0.5$, and $q=2$.}
    \label{fig_fi}
\end{figure*}
For the numerical simulations, we set $r=1$ and consider several TDE functions having the same prescribed blow-up time $T_\phi$. The corresponding systems have the same least uniform settling-time bound $T_\phi$, whereas their transient convergence behaviors and individual settling times may differ. The constructions below are stated for general $r>0$, with $r=1$ used in the numerical comparison.

\paragraph{Power-law finite-time convergence}

Let $0<\alpha<1$ and choose
$$
\phi(t)=-\frac{1}{1-\alpha}\ln\left(1-\frac{t}{T_\phi}\right),\quad 0\leq t<T_\phi.
$$
Then $\phi^{-1}(s)=T_\phi(1-e^{-(1-\alpha)s})$, and the corresponding differential equation~\eqref{gen_eq}  with $g$ defined by~\eqref{form_g} is
\begin{equation}\label{eq_log}
\dot v=-\frac{r^{1-\alpha}}{(1-\alpha)T_\phi}v^\alpha.
\end{equation}
For every $v_0\in(0,r]$, the solution of~\eqref{eq_log} is
$$
v(t)=\left(v_0^{1-\alpha}-\frac{r^{1-\alpha}t}{T_\phi}\right)^{\frac{1}{1-\alpha}},\quad 0\leq t<T(v_0),
$$
where $T(v_0)=T_\phi(v_0/r)^{1-\alpha}$.

\paragraph{Rational finite-time convergence}

Consider $\phi(t)=t/(T_\phi-t)$ for $0\leq t<T_\phi$. Its inverse is $\phi^{-1}(s)=T_\phi s/(1+s)$, and the corresponding equation~\eqref{gen_eq} takes the form
\begin{equation}\label{eq_rational}
\dot v=-\frac{1}{T_\phi}v\left(1+\ln\frac{r}{v}\right)^2.
\end{equation}
For every $v_0\in(0,r]$, the solution of~\eqref{eq_rational} is
$$
v(t)=r e^{1-\left(\frac{1}{1+\ln(r/v_0)}-\frac{t}{T_\phi}\right)^{-1}},\quad 0\leq t<T(v_0),
$$
where $T(v_0)=T_\phi/(1+\ln(r/v_0))$.

\paragraph{Power-singular finite-time convergence}

Let $q>0$ and choose $\phi(t)=(1-t/T_\phi)^{-q}-1$ for $0\leq t<T_\phi$. Then $\phi^{-1}(s)=T_\phi(1-(1+s)^{-1/q})$, and the corresponding equation~\eqref{gen_eq} is
\begin{equation}\label{eq_power}
\dot v=-\frac{q}{T_\phi}v\left(1+\ln\frac{r}{v}\right)^{1+\frac{1}{q}}.
\end{equation}
For every $v_0\in(0,r]$, the solution of~\eqref{eq_power} is
$$
v(t)=r e^{1-\left((1+\ln(r/v_0))^{-1/q}-\frac{t}{T_\phi}\right)^{-q}},\, 0\leq t<T(v_0),
$$
where $T(v_0)=T_\phi(1+\ln(r/v_0))^{-1/q}$.

\paragraph{Exponential-singular finite-time convergence}

Consider $\phi(t)=e^{t/(T_\phi-t)}-1$ for $0\leq t<T_\phi$. Its inverse is $\phi^{-1}(s)=T_\phi\ln(1+s)/(1+\ln(1+s))$, and we write~\eqref{gen_eq} using~\eqref{form_g} in the form
\begin{equation}\label{eq_expsing}
\dot v=-\frac{1}{T_\phi}v\left(1+\ln\frac{r}{v}\right)\left(1+\ln\left(1+\ln\frac{r}{v}\right)\right)^2.
\end{equation}
For every $v_0\in(0,r]$, the solution of~\ref{eq_expsing} is
$$
v(t)=r e^{1-e^{\left(\frac{1}{1+\ln(1+\ln(r/v_0))}-\frac{t}{T_\phi}\right)^{-1}-1}},\, 0\leq t<T(v_0),
$$
where $T(v_0)=T_\phi/(1+\ln(1+\ln(r/v_0)))$.

In all the case studies above, the solutions are extended by setting $v(t)=0$ for $t\geq T(v_0)$. Setting $T(0)=0$, one has $\sup_{v_0\in[0,r]}T(v_0)=T_\phi$, with the supremum attained at $v_0=r$. Therefore, the origin is fixed-time convergent for $v_0\in[0,r]$ in all cases, with the same least uniform settling-time bound $T_\phi$. Nevertheless, different choices of the TDE function $\phi$ produce different transient convergence behaviors and, for the same initial condition, generally different settling times. The corresponding numerical simulations are shown in Fig.~\ref{fig_fi}.

\subsection{Relation to Other Convergence Frameworks}
\label{sec_relation}

The results presented in this section provide a unified framework for constructing autonomous systems with prescribed convergence behaviors through the choice of a TDE function $\phi$. The construction recovers classical polynomial and exponential convergence and extends to stretched-exponential, hyperexponential, iterated-exponential, finite-time, and fixed-time convergence. In each case, the TDE function determines the corresponding autonomous dynamics and provides an explicit description of the resulting trajectory.

For finite-time convergence, different choices of $\phi$ generate different transient behaviors while preserving the prescribed least uniform settling-time bound $T_\phi$. Indeed, the settling time is given by~\eqref{settling_time}, and $\sup_{v_0\in[0,r]}T(v_0)=T_\phi$. Since $T_\phi$ can be selected through the TDE function, the construction also permits a uniform settling-time bound to be prescribed {\em a priori} on the set of initial values $[0,r]$. This property is closely related to the notion of predefined-time convergence, while the present construction explicitly restricts the prescribed bound to a specified set of initial conditions.

Recent results on hyperexponential stability and stabilization provide Lyapunov conditions for convergence faster than any exponential rate~\cite{ZimenkoEfimovPolyakov2025}. In particular, consider a differential inequality of the form
$$
\dot V\leq-\beta(V^{-1})V,
$$
where $\beta$ is positive and satisfies the growth conditions required for hyperexponential convergence. Setting $\beta(q)=g(\ln(rq))$ gives
$$
\dot V\leq-Vg\left(\ln\frac{r}{V}\right).
$$
Replacing this differential inequality with equality yields a comparison differential equation of the form~\eqref{gen_eq}. Since $g(s)=\phi'(\phi^{-1}(s))$, the corresponding gain is
$$
\beta(q)=\phi'\left(\phi^{-1}\left(\ln(rq)\right)\right).
$$
Thus, rather than specifying the gain $\beta$ directly, the present construction specifies the TDE function $\phi$, which determines both the gain and the associated comparison trajectory.

The logarithmic variable $s=\ln(r/V)$ further clarifies the relation between different convergence regimes, since the corresponding comparison equation becomes $\dot s=g(s)$. In particular, the time required for $s$ to evolve from $s_0$ to infinity is determined by
$$
\int_{s_0}^{\infty}\frac{ds}{g(s)}.
$$
If this integral is infinite, convergence of $V$ to zero is asymptotic; if it is finite, $V$ reaches zero in finite time. Hyperexponential convergence belongs to the former case when $g$ satisfies the corresponding growth conditions, whereas finite-time convergence belongs to the latter. Hence, the same logarithmic comparison structure encompasses asymptotic, hyperexponential, and finite-time regimes through different choices of $g$, or equivalently, of $\phi$.

A particularly close connection arises with predefined-time Lyapunov constructions based on a normalized strictly increasing function $\kappa$ satisfying $\kappa(0)=0$ and $\lim_{v\to\infty}\kappa(v)=1$~\cite{SanchezTorresEtAl2018}. A representative comparison inequality has the form
$$
\dot V\leq-\frac{1}{(1-p)T_c}\frac{\kappa(V)^p}{\kappa'(V)},\quad 0\leq p<1.
$$
Introducing $w=\kappa(V)$, the corresponding comparison equation  becomes
$$
\dot w=-\frac{1}{(1-p)T_c}w^p,
$$
and its settling time is $T(V_0)=T_c\kappa(V_0)^{1-p}$. Since $\kappa(V_0)\to1$ as $V_0\to\infty$, one obtains $\sup_{V_0\geq0}T(V_0)=T_c$.

The same scalar dynamics can be represented in the logarithmic form used in this paper. For $0<V\leq r$, let $s=\ln(r/V)$ and define
$$
g(s)=\frac{1}{(1-p)T_c}
\frac{\kappa(re^{-s})^p}{re^{-s}\kappa'(re^{-s})}.
$$
Then
$$
-Vg\left(\ln\frac{r}{V}\right)
=
-\frac{1}{(1-p)T_c}\frac{\kappa(V)^p}{\kappa'(V)},
$$
so the two parametrizations generate the same scalar comparison dynamics for $V\in(0,r]$. Moreover,
$$
\int_s^\infty\frac{d\xi}{g(\xi)}
=
T_c\kappa(re^{-s})^{1-p}.
$$
For the finite-time construction considered here, the left-hand side equals $T_\phi-\phi^{-1}(s)$. Consequently,
$$
T_\phi-\phi^{-1}(s)
=
T_c\kappa(re^{-s})^{1-p}.
$$
Evaluating this relation at $s=0$ gives $T_\phi=T_c\kappa(r)^{1-p}$, and therefore
$$
\phi^{-1}(s)
=
T_c\left(\kappa(r)^{1-p}-\kappa(re^{-s})^{1-p}\right).
$$

This correspondence also clarifies the difference between the associated uniform settling-time bounds. In the global predefined-time construction, $\sup_{V_0\geq0}T(V_0)=T_c$, with the supremum approached as $V_0\to\infty$. In the present construction, the initial condition is restricted to $V_0\in[0,r]$, and the least uniform bound is $T_\phi=T_c\kappa(r)^{1-p}$, attained at $V_0=r$. Hence, $T_\phi<T_c$ for finite $r$, while $T_\phi\to T_c$ as $r\to\infty$.

The two parametrizations therefore emphasize complementary aspects of the same finite-time comparison mechanism. The predefined-time construction uses $\kappa$ to obtain a globally uniform designer-assigned settling-time bound, whereas the present framework uses $\phi$ to prescribe the comparison trajectory and its convergence behavior on a specified initial set. More generally, the $\phi$-based parametrization is not restricted to finite-time convergence and provides a common construction for asymptotic, exponential, hyperexponential, finite-time, and fixed-time convergence.

The paper~\cite{jammazi2024logarithmic} presents Lyapunov-based sufficient conditions for logarithmic and polynomial-logarithmic stabilization, including a global finite-time logarithmic stability result.
The nonautonomous sufficient conditions in~\cite{jammazi2024logarithmic} are formulated using scalar comparison equations with time-dependent coefficients.
In contrast, our approach parameterizes an autonomous scalar convergence law through the TDE function $\phi$, yielding an explicit trajectory and a characterization of the convergence behavior.

In the following sections, we show how our scalar convergence framework can be applied to design nonlinear feedback laws with prescribed stabilization and reaching properties.

\section{Stabilization of Control-Affine Systems}
\label{sec_stabilization}

The prescribed Lyapunov dynamics can  be realized directly for a class of control-affine systems.
Consider
\begin{equation}\label{cs}
\dot x=f(x)+G(x)u,
\end{equation}
where $x=(x_1,...,x_n)^\top\in D\subset \mathbb R^n$ is the state, $D$ is a domain containing the origin, $u=(u_1,...,u_m)^\top\in\mathbb R^m$ is the control,  $f:D\to{\mathbb R}^n$ and $G:D\to {\mathbb R}^{n\times m}$ are continuously differentiable.

For any differentiable function $V:D\to \mathbb R$, its time derivative along trajectories of system~\eqref{cs} is defined as
\begin{equation}\label{Vdot}
\dot V(x,u)=L_fV(x)+L_GV(x)\,u,
\end{equation}
where
$$
L_fV(x) = \frac{\partial V(x)}{\partial x} f(x)  = \sum_{j=1}^n \frac{\partial V(x)}{\partial x_j}f_j(x),
$$
$$
L_GV(x) =\frac{\partial V(x)}{\partial x} G(x)
=\left(\sum_{j=1}^n
\frac{\partial V(x)}{\partial x_j}G_{ji}(x)
\right)_{i=1}^m,
$$
and $\frac{\partial V(x)}{\partial x}$ is treated as a row vector.

Prescribed scalar dynamics for  $V(x(t))$  can be realized along closed-loop trajectories through a suitable feedback law, as shown below.

\begin{proposition}\label{prop_design}
Let $r>0$, and let  $V\in C^1({D};{\mathbb R}_{\ge 0})$ satisfy $V(x)=0$ only at $x=0$. Define
$$
D_r= \{x\in D: 0<V(x)<r\}
$$
and assume that
$$
L_GV(x)\neq0\; \text{for all}\; x\in D_r.
$$
For a continuous function $g:{\mathbb R}_{>0}\to{\mathbb R}_{>0}$, define the state feedback law $w:D_r\to {\mathbb R}^m$ by
\begin{equation}\label{feedback}
w(x)=-\frac{L_GV(x)^\top}{\|L_GV(x)\|^2}\left(L_fV(x)+q(V(x))\right),
\end{equation}
where
$$
q(v)=v g(\ln(r/v))\; \text{for}\; v\in (0,r).
$$
Then, for every initial state $x(0)=x_0\in D_r$, every
corresponding solution $x(t)$
of the closed-loop system~\eqref{cs} with $u=w(x)$ satisfies
$$
\dot v(t)=-q(v(t))=-v(t)g\left(\ln\frac{r}{v(t)}\right),\;
v(t)=V(x(t)),
$$
for as long as $x(t)\in D_r$.
\end{proposition}

\begin{proof}
Let $x(t)$ be any solution of the closed-loop system~\eqref{cs} with
the control $u=w(x)$ given by~\eqref{feedback} and $x(0)=x_0\in D_r$. For as long as $x(t)\in D_r$,
the condition $L_GV(x(t))\neq 0$ ensures that the feedback
law~\eqref{feedback} is well-defined. Substituting \eqref{feedback} into
\eqref{Vdot} and using
$$
L_GV(x)\bigl(L_GV(x)\bigr)^\top
=\|L_GV(x)\|^2,
$$
we obtain:
\begin{align*}
&\dot V(x,w(x))
=L_fV(x)+L_GV(x)w(x)\\
&=L_fV(x)
-\frac{L_GV(x)\bigl(L_GV(x)\bigr)^\top}
       {\|L_GV(x)\|_2^2}
 \bigl(L_fV(x)+q(V(x))\bigr)\\
&=-q(V(x)).
\end{align*}
Therefore, setting $v(t)=V(x(t))$ yields
$$
\dot v(t)
=-q(v(t))
=-v(t)g\!\left(\ln\frac{r}{v(t)}\right).
$$
\end{proof}

\begin{remark}\label{rem_CLF}
The feedback law in the preceding proposition is defined on the punctured domain where $L_GV\neq0$. Its behavior near the origin depends on the relative orders of $L_fV$, $L_GV$, and $q(V)$. In particular, the identity $\dot V=-q(V)$ does not by itself imply that the feedback remains bounded near the origin or admits a continuous extension to the origin.
We do not describe this continuity issue by
imposing extra assumptions on a control Lyapunov function, such as the small control property~\cite{sontag1989universal} and its modification~\cite{zuyev2000stabilization}, leaving such a characterization for future work.
In the following case study, the regularity of the proposed feedback law at the origin is verified explicitly.
\end{remark}

\paragraph{Example: Fully Actuated Lorenz System}

\begin{figure*}[t]
    \centering
    \includegraphics[width=\linewidth]{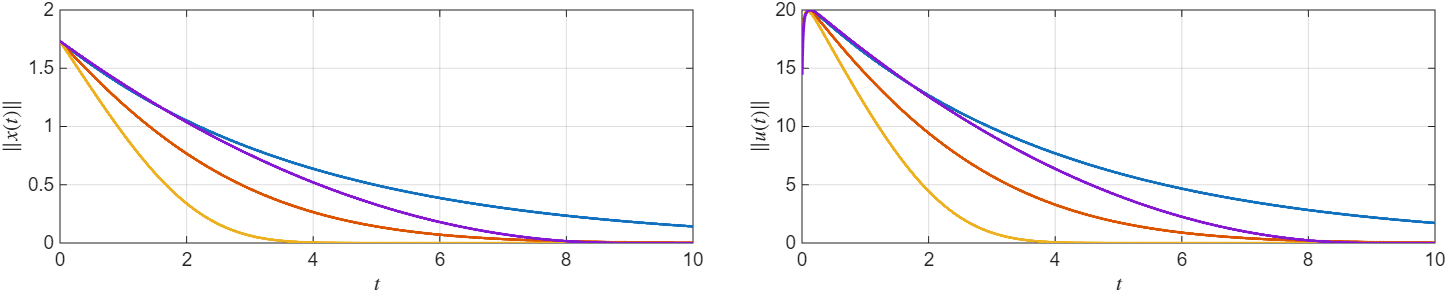}
    \caption{Time plots of the state norm and control norm for the controlled Lorenz system~\eqref{Lorenz},~\eqref{feedback_Lorenz} with $u(t)=w(x(t))$ and $x(0)=(1,1,1)^\top$: exponential (blue), power hyperexponential (orange), double-exponential (yellow), and finite-time (purple) convergence.}
    \label{fig:lorenz}
\end{figure*}

Consider the fully actuated Lorenz system:
\begin{equation}\label{Lorenz}
\begin{aligned}
&\dot x_1=\sigma(x_2-x_1)+u_1,\\
&\dot x_2=x_1(\varrho-x_3)-x_2+u_2,\\
&\dot x_3=x_1x_2-\beta_Lx_3+u_3,\quad x\in {\mathbb R}^3,\;u\in {\mathbb R}^3,
\end{aligned}
\end{equation}
where $\sigma$, $\varrho$ and $\beta_L$ are parameters.
Let $V(x)=\frac12\|x\|^2$, then
$$
\begin{aligned}
& L_fV(x)=(\sigma+\varrho)x_1x_2-\sigma x_1^2-x_2^2-\beta_Lx_3^2,\\ & L_GV=x^\top.
\end{aligned}
$$
Hence, $\|L_GV(x)\|^2=\|x\|^2$, and the assumptions of Proposition~\ref{prop_design} are satisfied for every $r>0$ with
$$
D_r = \{x\in{\mathbb R}^3:0<\|x\|<\sqrt{2r}\}.
$$
The feedback proposed in~\eqref{feedback} is
\begin{equation}\label{feedback_Lorenz}
w(x)=-\frac{x}{\|x\|^2}\left(L_fV(x)+V(x)g\left(\ln\frac{r}{V(x)}\right)\right),
\end{equation}
and therefore $\dot V=-Vg(\ln(r/V))$ along trajectories of the closed-loop system~\eqref{Lorenz} with $u=w(x)$, so that the convergence law in the corresponding equation~\eqref{gen_eq} is realized exactly.

For this system, $L_fV(x)=O(\|x\|^2)$ as $x\to0$, so that $xL_fV(x)/\|x\|^2=O(\|x\|)$. Thus, the regularity of the feedback law~\eqref{feedback_Lorenz} at the origin is determined by the prescribed term $xq(V(x))/\|x\|^2$, whose magnitude is $q(V)/\|x\|$.

For exponential convergence in Corollary~\ref{cor_ln}, case 3, $q(V)=\lambda V$, and hence $q(V(x))/\|x\|=(\lambda/2)\|x\|\to0$ as $x\to 0$. For power-type hyperexponential convergence (Corollary~\ref{cor_ln}, case 4), $q(V)=\lambda V(\ln(r/V))^\beta$, $0<\beta<1$, and
$$
\frac{q(V(x))}{\|x\|}=\frac{\lambda}{2}\|x\|\left(\ln\frac{2r}{\|x\|^2}\right)^\beta\to0\;\;
\text{as}\;\;x\to 0.
\;
$$
Similarly, for double-exponential convergence (Corollary~\ref{cor_ln}, case 5), $q(V)=\lambda V\ln(r/V)$, and
$$
\frac{q(V(x))}{\|x\|}=\frac{\lambda}{2}\|x\|\ln\frac{2r}{\|x\|^2}\to0\;\;
\text{as}\;\;x\to 0.
$$
Hence, in all these three cases the feedback law $w(x)$, defined by~\eqref{feedback_Lorenz} for $x\in D_r$, admits the continuous extension $w(0)=0$.

For the power-law finite-time case corresponding to equation~\eqref{eq_log}, $q(V)=\lambda V^\alpha$, $\lambda=\frac{r^{1-\alpha}}{(1-\alpha)T_\phi}$, $0<\alpha<1$,  and therefore
$$
\frac{q(V(x))}{\|x\|}=\lambda2^{-\alpha}\|x\|^{2\alpha-1}.
$$
Thus, the prescribed part of the feedback tends to zero if $\alpha>1/2$, remains bounded but generally has no limit as $x\to0$ if $\alpha=1/2$, and becomes unbounded if $\alpha<1/2$. Thus, $\alpha>1/2$ guarantees that the feedback law $w(x)$ in~\eqref{feedback_Lorenz} admits the continuous extension $w(0)=0$.

Since $V(x)=\frac12\|x\|^2$ and $\dot V=-q(V)<0$ for $x\in D_r$, every solution starting in $D_r$ remains in the compact sublevel set $\{x\in\mathbb R^3:V(x)\leq V(x_0)\}$. In all the above cases for which the feedback admits the continuous extension $w(0)=0$, the origin is an equilibrium of the corresponding closed-loop system. Thus, the prescribed convergence properties of $V(x(t))$ imply the corresponding convergence properties of the state.

For the numerical simulations, we use the classical Lorenz parameters $\sigma=10$, $\varrho=28$, and $\beta_L=8/3$, with $x(0)=(1,1,1)^\top$. We set $r=10$, $\lambda=0.5$, $\beta=0.5$, and $\alpha=0.75$. The same initial condition and parameters are used in all cases, with only the prescribed convergence law being changed. Figure~\ref{fig:lorenz} shows the time evolution of the state norm $\|x(t)\|$ and the control norm $\|u(t)\|$ over the interval $t\in[0,10]$, obtained by numerically solving the closed-loop system~\eqref{Lorenz} with $u=w(x)$ of the form~\eqref{feedback_Lorenz}.

\section{Application to Sliding Mode Control}
\label{sec_sliding}

Sliding mode control is a well-established approach to the control of uncertain nonlinear systems and has been extensively studied due to its robustness with respect to matched uncertainties and disturbances~\cite{Utkin1992,EdwardsSpurgeon1998}. The control design typically consists of defining a sliding manifold and constructing a control law that ensures convergence of the system trajectories to this manifold.

The reaching phase determines how the sliding variable approaches the prescribed manifold and therefore plays an important role in the transient behavior of the corresponding closed-loop system. Reaching-law-based sliding mode control has consequently received considerable attention, with constant-rate, exponential, power-type, and other reaching strategies developed to shape convergence toward the sliding manifold~\cite{GaoHung1993,Latosinski2017}. Finite-time convergence also underlies terminal and nonsingular terminal sliding mode designs~\cite{YuMan2002,FengYuMan2002}. More recently, uniform and prescribed reaching-time properties have been considered in the design of the reaching phase~\cite{CruzAncona2023}.

In the present framework, the reaching law is not selected directly. Instead, the desired convergence behavior is specified through the TDE function~$\phi$, from which the corresponding reaching dynamics are systematically constructed. This provides a unified description in which classical exponential and finite-time reaching laws are recovered as particular cases, while other choices of~$\phi$ generate hyperexponential and fixed-time reaching behaviors within the same framework.

\subsection{Prescribed Reaching Laws}

Consider the single-input nonlinear control-affine system
\begin{equation}
\dot{x}=f(x,t)+h(x,t)u,
\label{sm_system}
\end{equation}
where $x\in D\subset \mathbb{R}^n$, $u\in\mathbb{R}$ is the control input, $D$ is a domain,
and $f,h:D\times {\mathbb R}_{\ge 0} \to{\mathbb R}^n$ are continuously differentiable.
Let $s:D\times\mathbb{R}_{\geq0}\to\mathbb{R}$ be a continuously differentiable scalar function defining the set
\begin{equation}\label{S_t}
\mathcal{S}(t)=\{x\in D:s(x,t)=0\}\neq \emptyset\;\;
\text{for each}\; t\ge 0.
\end{equation}
Following standard terminology in sliding mode control~\cite{Utkin1992}, we refer to $S(t)$ as the sliding manifold
and to the scalar quantity~$s$ as the sliding variable. At this stage, however, no regularity condition ensuring that $S(t)$ is a manifold in the differential-geometric sense is imposed.
We assume that the system  constrained to $S(t)$ admits well-defined reduced-order dynamics and that $s$ has been selected so that these dynamics possess the desired properties.

The sliding mode control problem can then be separated into two parts. During the reaching phase, the control steers the system trajectory from an initial state outside~$\mathcal{S}(0)$ toward the sliding manifold. Once $s=0$ is reached, the control maintains the trajectory on~$\mathcal{S}(t)$, and its subsequent evolution is governed by the reduced-order dynamics determined by the choice of the sliding manifold. In our study, $s(x,t)$ is assumed to be given, and the proposed framework is applied to design the convergence behavior during the reaching phase.

Differentiating the sliding variable along the trajectories of~\eqref{sm_system} gives
$$
\dot{s}=\frac{\partial s}{\partial t}+\frac{\partial s}{\partial x}f(x,t)+\frac{\partial s}{\partial x}h(x,t)u.
$$
Introducing
\begin{equation}\label{ab}
\begin{aligned}
a(x,t)&=\frac{\partial s(x,t)}{\partial t}+\frac{\partial s(x,t)}{\partial x}f(x,t),\\
b(x,t)&=\frac{\partial s(x,t)}{\partial x}h(x,t),
\end{aligned}
\end{equation}
the sliding variable dynamics take the form
\begin{equation}
\dot{s}=a(x,t)+b(x,t)u.
\label{sm_dynamics}
\end{equation}
We assume that $b(x,t)\neq0$ for all $x\in D$ and $t\ge 0$, so that the sliding variable has relative degree one with respect to the control input.
Under this assumption, the gradient $\partial s(x,t)/\partial x$ does not vanish for every $x\in D$ and $t\ge 0$.
Therefore, each $\mathcal S(t)$ is a $C^1$ hypersurface.

For a given $r>0$, consider the set
$$
X_r=\{(x,t)\in D\times {\mathbb R}_{\ge 0}\,:\, 0<|s(x,t)|<r\},
$$
and define the feedback control:
\begin{equation}
u=-\frac{1}{b(x,t)}\left(a(x,t)+s\,g\left(\ln\frac{r}{|s|}\right)\right),\,(x,t)\in X_r,
\label{sm_controller}
\end{equation}
where $g:{\mathbb R}_{>0}\to {\mathbb R}_{>0}$ is a continuous function.
Substitution of~\eqref{sm_controller} into~\eqref{sm_dynamics} yields
\begin{equation}
\dot{s}=-s\,g\left(\ln\frac{r}{|s|}\right),\quad 0<|s|<r.
\label{sm_reaching}
\end{equation}
Since $g(\ln (r/|s|))>0$ on the considered range, the magnitude of the sliding variable strictly decreases whenever it is nonzero. In particular, setting $v=|s|$ gives
\begin{equation}\label{v_eq}
\dot{v}=-v\,g\left(\ln\frac{r}{v}\right),\quad 0<v<r.
\end{equation}
Thus, the reaching problem is reduced exactly to the scalar convergence problem~\eqref{gen_eq}. Moreover,
for an initial condition satisfying $0<|s(x(0),0)|<r$, the condition  $0<|s(x(t),t)|<r$ is preserved along the closed-loop solution $x(t)\in D$.
Hence, the logarithmic coordinate remains well defined
before reaching, as long as the closed-loop solution exists and remains in $D$.

On the sliding manifold $s=0$, the nominal equivalent control is
\begin{equation}\label{u_eq}
u_{\mathrm{eq}}=-\frac{a(x,t)}{b(x,t)},
\end{equation}
for which $\dot{s}=0$.
If the sliding manifold is reached in finite time, the trajectory can subsequently be continued on $S(t)$ under this control, provided the corresponding solution exists and remains in $D$.

\begin{remark}
Global existence of solutions to the closed-loop system in $D$ cannot, in general, be established from the sliding variable dynamics~\eqref{sm_reaching} alone, since the full state may exhibit finite escape even when $|s|$ is small.
To illustrate this issue, consider the system
\begin{equation}\label{2Dex}
\dot x_1=u,\; \dot x_2=x_2^2,
\end{equation}
with $D=\mathbb{R}^2$ and $s(x,t)=x_1$.
Choosing $g\equiv1$ gives the feedback $u=-x_1$ by formula~\eqref{sm_controller}.
For $x_1(0)=c\in(0,r)$ and $x_2(0)=1$, the solution of the closed-loop system~\eqref{2Dex},~\eqref{sm_controller} is
$$
x_1(t)=ce^{-t},\;
x_2(t)=\frac{1}{1-t},\quad 0\leq t<1.
$$
Thus, $x_2(t)$ blows up as $t\uparrow1$, although $(x(t),t)\in X_r$ for $t\in [0,1)$ and
$$
ce^{-1}<|s(x(t),t)|\leq c<r.
$$
\end{remark}

To exclude finite escape while the magnitude of the sliding variable remains bounded away from zero and $r$, we impose the following assumption.

\begin{assumption}[$s$-extendability]\label{as_ext}
Let $x:[0,T)\to D$, where $T<\infty$, be a solution
of the closed-loop system~\eqref{sm_system},~\eqref{sm_controller} satisfying
$(x(t),t)\in X_r$ for all $t\in[0,T)$.
If there exist constants $0<\varepsilon<\rho<r$ such that
$$
\varepsilon \leq |s(x(t),t)| \leq \rho
\qquad \text{for all } t\in[0,T),
$$
then $x(\cdot)$ can be extended to a solution on
$[0,T_+)$ for some $T_+>T$, with
$(x(t),t)\in X_r$ for all $t\in[0,T_+)$.
\end{assumption}

\begin{theorem}
\label{thm_sm_reaching}
Consider system~\eqref{sm_system}
with the sliding manifold~\eqref{S_t} defined by a function $s\in C^2(D\times {\mathbb R}_\ge 0)$,
and suppose that $b(x,t)\neq0$ for all $(x,t)\in D\times {\mathbb R}_\ge 0$ in~\eqref{ab}.
For a given $r>0$ and a
locally Lipschitz continuous function
$g: \mathbb R_{>0}\to \mathbb R_{>0}$,
let the feedback control be defined by~\eqref{sm_controller}, and suppose that Assumption~\ref{as_ext} holds.

Then,
for every initial condition $x(0)=x_0$ satisfying $(x_0,0)\in X_r$,
the closed-loop system~\eqref{sm_system},~\eqref{sm_controller} admits a unique
maximal solution satisfying $(x(t),t)\in X_r$. Its maximal
interval is $[0,T(s_0))$, where
$$
s_0=s(x_0,0),
\;
T(s_0)
=
\int_{\ln(r/|s_0|)}^\infty\frac{dz}{g(z)}\le \infty.
$$
Along this solution,
\begin{equation}\label{s_eq}
\frac{d}{dt}|s(x(t),t)|=-|s(x(t),t)|\,g\left(\ln\frac{r}{|s(x(t),t)|}\right),
\end{equation}
and
$$
\lim_{t\uparrow T(s_0)}s(x(t),t)=0.
$$

Moreover, if $g$ admits representation~\eqref{form_g} with a TDE function $\phi$ satisfying the assumptions of Lemma~\ref{thm_g}, then $T(s_0)=\infty$ and
\begin{equation}\label{s_form}
s(x(t),t)=\operatorname{sgn}(s_0)\,r e^{-\phi\left(t+\phi^{-1}\left(\ln\frac{r}{|s_0|}\right)\right)},\; t\ge 0.
\end{equation}
The asymptotic convergence rates of $s(x(t),t)$ are characterized by Theorem~\ref{thm_as_decay}.

If $g$ admits representation~\eqref{form_g} with a TDE function $\phi:[0,T_\phi)\to {\mathbb R}_{\ge 0}$ satisfying the assumptions of Theorem~\ref{thm_ft_decay}, then the sliding variable converges to zero as $t\uparrow T(s_0)$, where
\begin{equation}\label{T_s0}
T(s_0)=T_\phi-\phi^{-1}\left(\ln\frac{r}{|s_0|}\right),
\end{equation}
Moreover,
\begin{equation}\label{T_sup}
\sup_{0<|s_0|<r}T(s_0)=T_\phi,
\end{equation}
so $T_\phi$ is the least uniform upper bound on the  convergence time over $0<|s_0|<r$.
\end{theorem}

\begin{proof}
Under the above regularity assumptions, the functions $a(x,t)$ and $b(x,t)$, defined by~\eqref{ab},
are continuously differentiable. Since $b\neq0$ and $g$
is locally Lipschitz continuous, the closed-loop  system~\eqref{sm_system},~\eqref{sm_controller}, written as $\dot x= F(x,t)$, has
continuous right-hand side $F(x,t)$, which is locally Lipschitz in $x$, locally
uniformly in $t$, on $X_r$. Thus, there exists
its unique maximal solution $x:[0,\tau)\to D$ satisfying
$(x(t),t)\in X_r$.

Substitution of the feedback control~\eqref{sm_controller} into the sliding
variable dynamics~\eqref{sm_dynamics} gives~\eqref{s_eq},
Since $s(x(t),t)\neq0$ on $[0,\tau)$, its magnitude $v(t)=|s(x(t),t)|$
satisfies~\eqref{v_eq} with $\dot v(t)<0$.
Thus, $0<v(t)\leq v_0=|s_0|<r$. Separating variables in equation~\eqref{v_eq} yields
\[
t
=
\int_{v(t)}^{v_0}
\frac{d\xi}{\xi\,g(\ln(r/\xi))},
\qquad 0\leq t<\tau.
\]
For every such $t$, the integral is strictly smaller
than $T(v_0)$, so $\tau\leq T(v_0)$.

Suppose that $\tau<T(v_0)$. Since $v$ is positive and
decreasing, the limit
$
\ell=\lim_{t\uparrow\tau}v(t)\geq0
$
exists. If $\ell=0$, the integral identity gives
$\tau=T(v_0)$, a contradiction. Hence, $\ell>0$.
Choose constants
$$
0<\varepsilon<\ell,
\qquad
v_0<\rho<r.
$$
Then
$$
\varepsilon\leq |s(x(t),t)|\leq\rho
\quad\text{for all }t\in[0,\tau).
$$
By Assumption~\ref{as_ext}, the solution can be extended in $X_r$
beyond $\tau$, contradicting maximality. Therefore,
$\tau=T(v_0)$.

If $T(v_0)<\infty$, the integral identity implies that
$v(t)\to0$ as $t\uparrow T(v_0)$. If $T(v_0)=\infty$,
a positive limit $\ell$ would make
$$
\int_{\ell}^{v_0}
\frac{d\xi}{\xi\,g(\ln(r/\xi))}<\infty,
$$
contradicting the same identity as $t\to\infty$.
Thus, $v(t)\to0$ in both cases.

If the function $g$ is represented in terms of a TDE function $\phi$ satisfying the assumption of Lemma~\ref{thm_g}, then the solution of~\eqref{s_eq} is $s(x(t),t)=\operatorname{sgn}(s_0)v(t)$,
where $v(t)$ is given by~\eqref{general_solution},
which proves~\eqref{s_form}.
The convergence properties follow directly from Lemma~\ref{thm_g} and Theorem~\ref{thm_as_decay}.

Under the assumptions of Theorem~\ref{thm_ft_decay}, the corresponding scalar solution $v(t)$ tends to zero as
$
t\uparrow
T(s_0)=T_\phi-\phi^{-1}(\ln(r/|s_0|)).
$
Moreover, as $|s_0| \uparrow r$, one has $\ln(r/|s_0|)\to0$ and $\phi^{-1}(\ln(r/|s_0|))\to0$,
which yields~\eqref{T_sup}.
\end{proof}

\begin{remark}
The prescribed convergence function affects only the reaching dynamics. The sliding manifold, and hence the reduced-order dynamics after reaching, remain unchanged. Different convergence behaviors can therefore be generated by modifying the TDE function~$\phi$ without redesigning the sliding manifold.
\end{remark}

\begin{corollary}[Particular Sliding Mode Convergence Laws]
\label{cor_reaching_laws}
Under the assumptions of Theorem~\ref{thm_sm_reaching},
let  $g$ be defined by~\eqref{form_g} in terms of a TDE function~$\phi$. Then the following reaching laws are obtained by particular choices of~$\phi$:

\begin{itemize}

\item[(a)] \emph{Exponential convergence.} Let $\phi(t)=\lambda t$, where $\lambda>0$. Then $g(\sigma)=\lambda$, and the prescribed reaching dynamics~\eqref{s_eq} reduce to
$
\dot s=-\lambda s
$.
For every $0<|s_0|<r$, the solution is
$$
s(x(t),t)=s_0e^{-\lambda t}.
$$

\item[(b)] \emph{Power-type finite-time reaching.} Let $\alpha\in (0,1)$, $\lambda>0$, and
$
\phi(t)=-\frac{1}{1-\alpha}\ln\left(1-\lambda(1-\alpha)r^{\alpha-1}t\right)$ for $0\leq t<T_\phi$,
where
$$
T_\phi=\frac{r^{1-\alpha}}{\lambda(1-\alpha)}.
$$
Then
$
g(\sigma)=\lambda r^{\alpha-1}e^{(1-\alpha)\sigma}
$,
and hence
$
\dot s=-\lambda |s|^\alpha\operatorname{sgn}(s)
$.
For every $0<|s_0|<r$, the sliding manifold is reached at
$$
T(s_0)=\frac{|s_0|^{1-\alpha}}{\lambda(1-\alpha)},
$$
and
$
\sup_{0<|s_0|<r}T(s_0)=\frac{r^{1-\alpha}}{\lambda(1-\alpha)}=T_\phi
$.

\item[(c)] \emph{Constant-rate reaching.} The boundary choice $\alpha=0$ in the preceding finite-time construction gives
$
\phi(t)=-\ln\left(1-\frac{\lambda}{r}t\right) $ for $0\leq t<\frac{r}{\lambda}$,
and
$
g(\sigma)=\frac{\lambda}{r}e^\sigma
$.
This yields
$
\dot s=-\lambda\operatorname{sgn}(s)$  as $s\neq0$.
The corresponding reaching time is
$$
T(s_0)=\frac{|s_0|}{\lambda},
$$
with
$
\sup_{0<|s_0|<r}T(s_0)=\frac{r}{\lambda}
$.

\item[(d)] \emph{Power-type hyperexponential convergence.} Let $k>1$ and $\phi(t)=t^k$. Then
$
g(\sigma)=k\sigma^{1-\frac{1}{k}}
$,
and the prescribed reaching dynamics~\eqref{s_eq} become
$$
\dot s=-ks\left(\ln\frac{r}{|s|}\right)^{1-\frac{1}{k}}.
$$
For every $0<|s_0|<r$, the solution is
$$
s(x(t),t)=\operatorname{sgn}(s_0)\,r e^{-\left[t+\left(\ln\frac{r}{|s_0|}\right)^{1/k}\right]^k}.
$$

\item[(e)] \emph{Double-exponential convergence.} Let $\phi(t)=e^{\lambda t}-1$, where $\lambda>0$. Then
$
g(\sigma)=\lambda(1+\sigma)
$,
and the prescribed reaching dynamics~\eqref{s_eq} become
$$
\dot s=-\lambda s\left(1+\ln\frac{r}{|s|}\right).
$$
For every $0<|s_0|<r$, the solution is
$$
s(x(t),t)=\operatorname{sgn}(s_0)\,r e^{1-\left(1+\ln\frac{r}{|s_0|}\right)e^{\lambda t}}.
$$
\end{itemize}
\end{corollary}

\begin{proof}
For each choice of~$\phi$, the corresponding convergence-generating function is obtained from~\eqref{form_g} as $g(\sigma)=\phi'(\phi^{-1}(\sigma))$. Substitution of this $g$ into the prescribed reaching dynamics~\eqref{s_eq} yields the stated reaching laws. The explicit solutions in cases (a), (d), and (e) follow directly from the representation~\eqref{s_form} in Theorem~\ref{thm_sm_reaching}.
The  convergence time and its supremum in case (b) follow from~\eqref{T_s0} and~\eqref{T_sup}. In case (c), condition~\eqref{eg} is not satisfied, but the integral representation of $T(s_0)$ in Theorem~\ref{thm_sm_reaching} gives
$$
T(s_0)=\int_{\ln(r/|s_0|)}^\infty\frac{r}{\lambda}e^{-z}\,dz=\frac{|s_0|}{\lambda},
$$
and hence $\sup_{0<|s_0|<r}T(s_0)=r/\lambda$.\end{proof}

\subsection*{Examples}

\paragraph{Sliding Control of a Double Integrator}

Consider the double integrator system
\begin{equation}
\dot x_1=x_2,\; \dot x_2=u,
\quad x\in D={\mathbb R}^2,\; u\in \mathbb R,
\label{sm_double_integrator}
\end{equation}
with the control objective of stabilizing the origin. Define the sliding variable
$
s(x)=x_2+cx_1,
$
where $c>0$, and the corresponding sliding manifold
$$
\mathcal{S}=\{x\in\mathbb{R}^2:x_2+cx_1=0\}.
$$
Since the sliding variable has no explicit time dependence, we omit the time argument from $s$, $\mathcal{S}$ and related notations.
The sliding variable dynamics are
\begin{equation}\label{sliding1}
\dot s=u+cx_2.
\end{equation}
Thus, in the notation introduced above, $a(x)=cx_2$ and $b(x)=1$.

Let $r>0$ be such that $|s(0)|<r$, and let $\phi$ satisfy the assumptions of the corresponding convergence theorem, with $g(\sigma)=\phi'(\phi^{-1}(\sigma))$. The prescribed reaching controller~\eqref{sm_controller}, together with the nominal
equivalent control~\eqref{u_eq}, takes the form:
\begin{equation}
u=
\begin{cases}
-cx_2-s\,g\left(\ln\frac{r}{|s|}\right), & 0<|s|<r,\\
-cx_2, & s=0.
\end{cases}
\label{sm_double_control}
\end{equation}
Substitution of~\eqref{sm_double_control} into the sliding variable dynamics~\eqref{sliding1}
yields the prescribed convergence
 dynamics of the form~\eqref{s_eq} in Theorem~\ref{thm_sm_reaching} whenever $s\neq 0$. Hence, the choice of the TDE function~$\phi$ determines the convergence behavior of the sliding variable and, consequently, how the system trajectory approaches~$\mathcal{S}$.

\begin{figure*}[t]
\centering
\includegraphics[width=\linewidth]{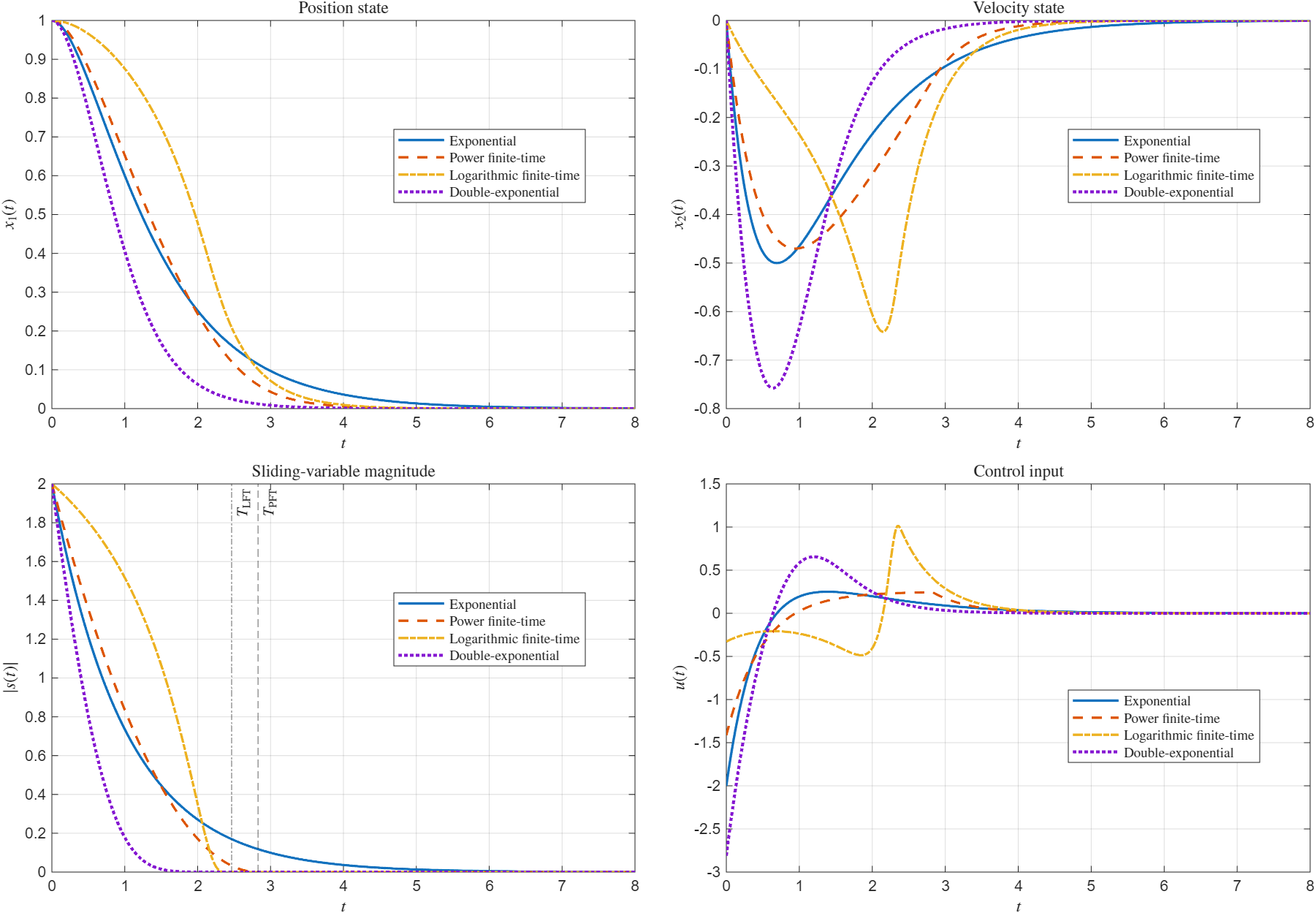}
\caption{Time plots of the state components, sliding-variable magnitude, and control input for system~\eqref{sm_double_integrator}: exponential (blue), power finite-time (orange), logarithmic finite-time (yellow), and double-exponential (purple) reaching laws. The vertical lines $T_{\mathrm{PFT}}$ and $T_{\mathrm{LFT}}$ indicate the corresponding theoretical reaching times. The parameters are $x(0)=(1,0)^\top$, $c=2$, and $r=3$.}
\label{fig_sl}
\end{figure*}
To address existence, uniqueness, and continuation of solutions to the closed-loop system~\eqref{sm_double_integrator},~\eqref{sm_double_control}, define
$
D_r=\{x\in\mathbb{R}^2:|s(x)|<r\}
$
and
\begin{equation}\label{h_s}
h(s)=
\begin{cases}
s\,g\!\left(\ln\frac{r}{|s|}\right), & 0<|s|<r,\\
0, & s=0.
\end{cases}
\end{equation}
Suppose that $g:{\mathbb R}_{>0}\to {\mathbb R}_{>0}$ is continuous
and satisfies the extendability condition of the form~\eqref{eg}:
\begin{equation}\label{lim_g}
\lim_{\rho\downarrow0}
\rho\,g\!\left(\ln\frac{r}{\rho}\right)=0.
\end{equation}
Then $h$, and hence the controller~\eqref{sm_double_control}, is continuous on its
domain. In the coordinates $(x_1,s)$, the closed-loop system~\eqref{sm_double_integrator},~\eqref{sm_double_control}
becomes
\begin{equation}\label{closedloop1}
\dot{s}=-h(s),\; \dot{x}_1=-cx_1+s.
\end{equation}
Continuity of the right-hand side of~\eqref{closedloop1} ensures local existence of solutions to the corresponding Cauchy problem. As $h(s)\neq 0$ for $s\ne0$, separation of variables in $\dot s = -h(s)$ gives a unique solution up to the first time $s=0$. Moreover,
$
\frac{d}{dt}\left(\frac{s^2}{2}\right)=-s\,h(s)\le0
$.
Therefore, a solution of $\dot s = -h(s)$ starting at $s=0$ remains there, and any
solution reaching $s=0$ at some time $T\ge 0$ has a unique continuation with $s(t)=0$ for all $t\ge T$.
Thus, the scalar dynamics for $s$ have a unique forward solution, even if
$h$ is not locally Lipschitz at the origin.

The remaining state components are uniquely determined by
$$
\begin{aligned}
&x_1(t)=e^{-ct}x_1(0)
+\int_0^t e^{-c(t-\tau)}s(\tau)\,d\tau,\\
&x_2(t)=s(t)-cx_1(t).
\end{aligned}
$$
Since \(|s(t)|\le|s(x(0))|<r\), these expressions imply
$$
|x_1(t)|
\le e^{-ct}|x_1(0)|
+\frac{|s(x(0))|}{c}(1-e^{-ct}).
$$
Hence, both state components remain bounded, and the trajectory
remains in a compact subset of $D_r$. Finite-time escape is
therefore impossible, and the unique closed-loop solution exists
for all $t\ge0$. In particular, bounded evolution of the sliding
variable admits continuation of the full state trajectory,
thereby establishing the $s$-extendability property required by
Assumption~\ref{as_ext} of Theorem~\ref{thm_sm_reaching}.

On the sliding manifold, $s=0$ implies $x_2=-cx_1$. The reduced-order dynamics on~$\mathcal{S}$ are therefore
$$
\dot x_1=-cx_1.
$$
If a solution of the closed-loop system~\eqref{sm_double_integrator} with~\eqref{sm_double_control} reaches $\mathcal S$ at some finite time $ T\ge0$, forward invariance of $\mathcal S$ implies that its subsequent evolution is described by
$$
\begin{aligned}
&x_1(t)=x_1(T)e^{-c(t-T)},\\
&x_2(t)=-cx_1(T)e^{-c(t-T)},\quad t\geq T.
\end{aligned}
$$
Hence, the selected manifold yields exponentially stable reduced-order dynamics, whereas the TDE function~$\phi$ determines how the manifold is approached. This explicitly separates the prescribed reaching behavior from the subsequent motion on the sliding manifold.
For choices describing asymptotic convergence, a trajectory starting outside $\mathcal S$ approaches it without reaching it in finite time.

For the numerical comparison, four TDE functions are considered, corresponding to exponential, finite-time power-type, power-type hyperexponential, and double-exponential convergence.
All four choices satisfy the continuity condition~\eqref{lim_g}.
The plant, initial condition, sliding manifold, and general controller structure are kept unchanged, while only the TDE function~$\phi$ is varied. Figure~\ref{fig_sl} shows the resulting state trajectories, sliding variable evolution, and control inputs, illustrating the different convergence behaviors generated within the same control structure.

\paragraph{Nonlinear Pendulum with Matched Disturbance}

Consider the nonlinear pendulum
\begin{equation}
\dot x_1=x_2,\quad \dot x_2=-\sin x_1+d(t)+u,
\label{sm_pendulum}
\end{equation}
where $d:\mathbb R_{\geq0}\to\mathbb R$ is an unknown measurable matched disturbance satisfying $|d(t)|\leq\Delta$ for some known constant $\Delta>0$. The control objective is to stabilize the origin despite the disturbance. Define the sliding variable $s=x_2+cx_1$, where $c>0$, and the corresponding sliding manifold $\mathcal{S}=\{x\in\mathbb{R}^2:x_2+cx_1=0\}$. Along the trajectories of~\eqref{sm_pendulum}, the sliding variable satisfies
\begin{equation}\label{s_pendulum}
\dot s=-\sin x_1+cx_2+d(t)+u.
\end{equation}

Let $r>0$ be such that $|s(0)|<r$, and let $g$ be generated by a TDE function~$\phi$ as in Theorem~\ref{thm_sm_reaching}. Consider the control law
\begin{equation}
u=\sin x_1-cx_2-\Delta\operatorname{sgn}(s)-h(s),
\label{sm_pendulum_control}
\end{equation}
where the function $h$ is defined by~\eqref{h_s}, assuming the extendability condition~\eqref{lim_g}.
The closed-loop system~\eqref{sm_pendulum},~\eqref{sm_pendulum_control} is interpreted in the Filippov sense~\cite{filippov1964differential,Utkin1992}, so that the discontinuous sign function is replaced by the set-valued map
\begin{equation}\label{Sgn}
\operatorname{Sgn}(s)=
\begin{cases}
\{\operatorname{sgn}(s)\}, & s\ne0,\\
[-1,1], & s=0.
\end{cases}
\end{equation}
The resulting sliding-variable dynamics~\eqref{s_pendulum}, with account for~\eqref{sm_pendulum_control} and~\eqref{Sgn}, satisfy the differential inclusion
\begin{equation}\label{s_inclusion}
\dot{s}\in d(t)-\Delta\operatorname{Sgn}(s)-h(s)
\end{equation}
almost everywhere.

For \(s\ne0\), the disturbance bound gives, almost everywhere,
$$
\begin{aligned}
\frac{d}{dt}|s|&=\operatorname{sgn}(s)\dot s\\
&=\operatorname{sgn}(s)d(t)-\Delta-|s|\,g\left(\ln\frac{r}{|s|}\right)\\
&\leq-|s|\,g\left(\ln\frac{r}{|s|}\right).
\end{aligned}
$$
Thus, the disturbance compensation term prevents the matched
disturbance from slowing convergence relative to the prescribed
nominal dynamics. Comparison with the corresponding nominal scalar
equation~\eqref{s_eq}, using the same initial sliding variable magnitude,
shows that the sliding variable  converges no slower than guaranteed by
Theorem~\ref{thm_sm_reaching}. Therefore, the nominal asymptotic convergence
bounds remain valid as upper bounds on $|s(t)|$, while, in the
finite-time case, the nominal reaching time provides an upper bound
on the actual reaching time.

The sliding manifold is forward invariant under the Filippov
dynamics. Indeed,
$
\frac{d}{dt}\left(\frac{s^2}{2}\right)\le0
$
almost everywhere, so a solution of~\eqref{s_inclusion} starting at $s=0$ remains there.

Under the above assumptions, local Filippov solutions exist. Moreover, the inequality $\frac{d}{dt}(s^2/2)\leq0$ implies $|s(t)|\leq|s(0)|<r$. Using the same variation-of-constants argument as in the preceding double integrator example, we conclude that both state components remain bounded and that the trajectory remains in a compact subset of $D_r$. Hence, finite-time escape is impossible, and every maximal Filippov solution exists for all $t\geq0$.

The disturbance compensation mechanism is consistent with the
equivalent-control interpretation of sliding motion
\cite{Utkin1992}. On $\mathcal S$, the condition $\dot{s}=0$ requires
the equivalent switching value
$$
\xi_{\mathrm{eq}}(t)=\frac{d(t)}{\Delta}\in[-1,1],
$$
which is admissible because $|d(t)|\le\Delta$. The resulting
equivalent control is
$$
u_{\mathrm{eq}}=\sin x_1-cx_2-d(t).
$$
This expression describes the ideal sliding motion and does not
require the disturbance to be measured for implementation of~\eqref{sm_pendulum_control}.

On the manifold, \(x_2=-cx_1\), and the reduced-order dynamics
are therefore
$
\dot{x}_1=-cx_1$.
Hence, the reduced-order dynamics are exponentially stable. If the
trajectory reaches $\mathcal S$ in finite time, its subsequent motion on
$\mathcal S$ converges exponentially to the origin.

If the sliding variable converges to zero asymptotically, the full state also
converges to the origin. Indeed, the identity $s=x_2+cx_1$ gives
$$
\dot{x}_1=-cx_1+s,\; x_2=s-cx_1.
$$
Since $c>0$, the first equation describes an exponentially stable
linear system driven by the vanishing input $s(t)$. Its solution
$$
x_1(t)=e^{-ct}x_1(0)
+\int_0^t e^{-c(t-\tau)}s(\tau)\,d\tau
$$
therefore tends to zero as $t\to\infty$. Thus,
\(x_2(t)=s(t)-cx_1(t)\to0\), establishing convergence of the full
state to the origin even when the sliding manifold is approached
only asymptotically.

\begin{figure*}
    \includegraphics[width=1\linewidth]{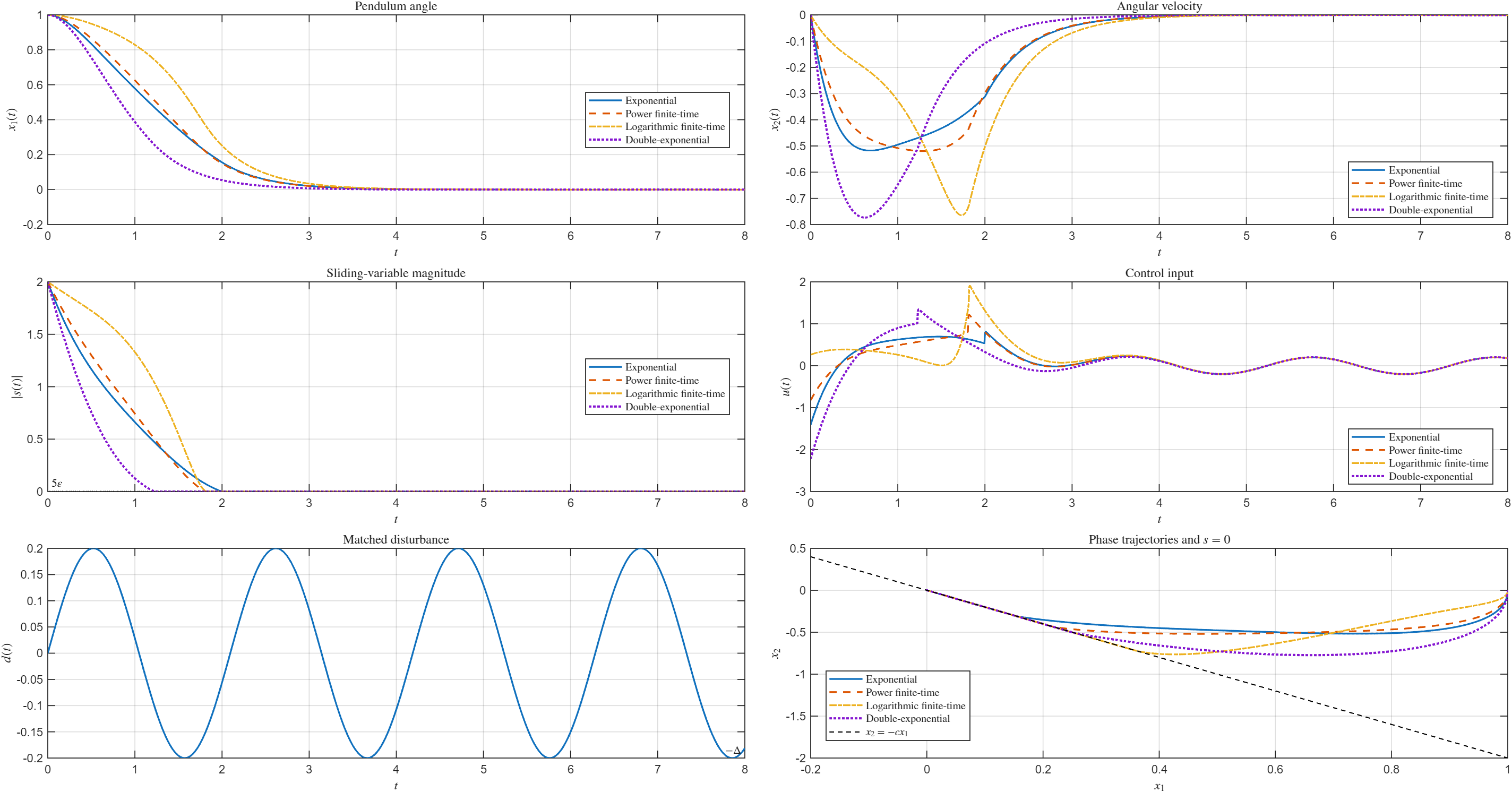}
    \caption{Time plots of the state components, sliding-variable magnitude, control input, and matched disturbance, together with the phase trajectories for system~\eqref{sm_pendulum}: exponential (blue), power finite-time (orange), logarithmic finite-time (yellow), and double-exponential (purple) reaching laws. The dashed black line denotes the sliding manifold $s=0$. The parameters are $x(0)=(1,0)^\top$, $c=2$, $r=3$, and $\Delta=0.2$, with $d(t)=0.2\sin(3t)$.}\label{fig_pend}
\end{figure*}

Figure~\ref{fig_pend} shows the numerical solutions of the corresponding closed-loop systems for $x(0)=(1,0)^\top$, $c=2$, $r=3$, and $d(t)=0.2\sin(3t)$ with $\Delta=0.2$. The reaching-law parameters are the same as in the preceding example. All four trajectories reach the sliding manifold in finite time and subsequently converge to the origin along it.

\paragraph{Stabilization of an Underactuated Rigid Body}

Consider the rotational dynamics of a rigid body expressed in the principal-axis frame,
\begin{equation}
\begin{aligned}
J_1\dot\omega_1&=(J_2-J_3)\omega_2\omega_3+u_1,\\
J_2\dot\omega_2&=(J_3-J_1)\omega_3\omega_1+u_2,\\
J_3\dot\omega_3&=(J_1-J_2)\omega_1\omega_2,
\end{aligned}
\label{rb_system}
\end{equation}
where $\omega=(\omega_1,\omega_2,\omega_3)^\top$ is the angular velocity vector, $J_i>0$ are the principal moments of inertia, and only two control torques $u_1$ and $u_2$ are available. Angular-velocity stabilization of a rigid body using two control torques is a classical underactuated control problem and has been studied using both smooth and discontinuous feedback designs (see, e.g.,~\cite{Reyhanoglu1996,zuyev2001partial} and the references therein). Here, the problem is reconsidered from the perspective of prescribed reaching dynamics.

Assume $J_1\neq J_2$ and define $\gamma=(J_1-J_2)/J_3\neq0$. The unactuated angular-velocity component then satisfies
$$
\dot\omega_3=\gamma\omega_1\omega_2.
$$
Thus, although no control torque acts directly along the third principal axis, the evolution of $\omega_3$ can be influenced through the nonlinear coupling between the two actuated components. The objective is to exploit this coupling to stabilize the complete angular-velocity vector at the origin.

We prescribe exponentially stable reduced-order dynamics $\dot\omega_3=-\lambda_3\omega_3$, where $\lambda_3>0$. In view of the unactuated dynamics, these dynamics are obtained whenever $\gamma\omega_1\omega_2+\lambda_3\omega_3=0$. Accordingly, define the sliding variables
\begin{equation}
s_1=\gamma\omega_1\omega_2+\lambda_3\omega_3,\quad s_2=\omega_1^2-\kappa^2\omega_2^2,\quad \kappa>0,
\label{rb_surfaces}
\end{equation}
and the corresponding sliding set
$$
\mathcal S=\{\omega\in\mathbb R^3:s_1(\omega)=0,\ s_2(\omega)=0\}.
$$
The first condition specifies the nonlinear coupling required to stabilize the unactuated component, whereas the second fixes the relative magnitudes of the two actuated angular velocities.

Indeed, on $\mathcal S$, the condition $s_1=0$ gives $\gamma\omega_1\omega_2=-\lambda_3\omega_3$, and hence
\begin{equation}
\dot\omega_3=-\lambda_3\omega_3.
\label{rb_reduced}
\end{equation}
Moreover, $s_2=0$ implies $|\omega_1|=\kappa|\omega_2|$. Combining this relation with $s_1=0$ gives
$$
\omega_1^2=\frac{\kappa\lambda_3|\omega_3|}{|\gamma|},\quad
\omega_2^2=\frac{\lambda_3|\omega_3|}{\kappa|\gamma|}.
$$
Thus, convergence of $\omega_3(t)$ to zero along $\mathcal S$ implies
convergence of the complete angular velocity vector to the origin.
Note that the sliding set $\mathcal S$ consists of two smooth curves intersecting at the origin with distinct tangent directions. Thus, ${\mathcal S}\setminus\{0\}$ is a smooth one-dimensional manifold, whereas $\mathcal S$ is not a manifold at the origin.

It remains to construct the control torques that drive the trajectories to $\mathcal S$. Write the first two equations of~\eqref{rb_system} as
$$
\dot\omega_1=a_1(\omega)+\frac{u_1}{J_1},\quad
\dot\omega_2=a_2(\omega)+\frac{u_2}{J_2},
$$
where
$$
a_1(\omega)=\frac{J_2-J_3}{J_1}\omega_2\omega_3,\quad
a_2(\omega)=\frac{J_3-J_1}{J_2}\omega_3\omega_1.
$$
Differentiating the sliding variables in~\eqref{rb_surfaces} along the trajectories of~\eqref{rb_system} yields
\begin{equation}
\begin{pmatrix}
\dot s_1\\
\dot s_2
\end{pmatrix}
=
A(\omega)+B(\omega)
\begin{pmatrix}
u_1\\
u_2
\end{pmatrix},
\label{rb_sliding_dynamics}
\end{equation}
where
$$
A(\omega)=
\begin{pmatrix}
\gamma(\omega_2a_1+\omega_1a_2)+\lambda_3\gamma\omega_1\omega_2\\
2\omega_1a_1-2\kappa^2\omega_2a_2
\end{pmatrix},
$$
$$
B(\omega)=
\begin{pmatrix}
\dfrac{\gamma\omega_2}{J_1} & \dfrac{\gamma\omega_1}{J_2}\\[2mm]
\dfrac{2\omega_1}{J_1} & -\dfrac{2\kappa^2\omega_2}{J_2}
\end{pmatrix}.
$$
It is easy to see that $B(\omega)$ is nonsingular outside the set
\[
Z=\{\omega\in\mathbb{R}^3:\omega_1=\omega_2=0\},
\]
and
\[
B^{-1}(\omega)
=
\frac{1}{\omega_1^2+\kappa^2\omega_2^2}
\begin{pmatrix}
\dfrac{J_1\kappa^2\omega_2}{\gamma}
&
\dfrac{J_1\omega_1}{2}\\[5pt]
\dfrac{J_2\omega_1}{\gamma}
&
-\dfrac{J_2\omega_2}{2}
\end{pmatrix}.
\]

To synchronize the convergence of the sliding variables, assume
that the initial condition satisfies
\begin{equation}
s_1(0)s_2(0)\ne0,
\qquad
\omega_3(0)s_1(0)\ge0.
\label{eq_euler-initial-conditions}
\end{equation}
We choose a constant $\eta\in(0,1)$ and set
\begin{equation}\label{initializations}
r_i=\frac{|s_i(0)|}{\eta},
\quad i=1,2.
\end{equation}
Let a TDE function $\phi$ and the corresponding $g(\sigma)=\phi'\!\left(\phi^{-1}(\sigma)\right)$
satisfy the assumptions of Theorem~\ref{thm_sm_reaching} for
finite-time convergence, and suppose that the functions
\begin{equation}\label{G_i}
G_i(s_i)=
\begin{cases}
s_i g\!\left(\ln\dfrac{r_i}{|s_i|}\right),
&0<|s_i|<r_i,\\
0,&s_i=0
\end{cases}
\end{equation}
are continuous on $(-r_i,r_i)$, $i=1,2$.

We define the feedback domain
$$
\Omega=
\left\{
\omega\in\mathbb{R}^3\setminus Z:
|s_1(\omega)|<r_1,\ |s_2(\omega)|<r_2
\right\}
$$
and introduce the controller
\begin{equation}
\begin{pmatrix}
u_1\\
u_2
\end{pmatrix}
=
-B^{-1}(\omega)
\left(
A(\omega)+
\begin{pmatrix}
G_1(s_1)\\
G_2(s_2)
\end{pmatrix}
\right).
\label{eq_euler-controller}
\end{equation}
Substitution of~\eqref{eq_euler-controller} into \eqref{rb_sliding_dynamics} gives
\begin{equation}\label{s_splitted}
\dot{s}_i=-G_i(s_i),
\qquad i=1,2.
\end{equation}
Since
$
\frac{|s_1(0)|}{r_1}
=
\frac{|s_2(0)|}{r_2}
=\eta$, solutions of the decoupled system~\eqref{s_splitted} are represented by
\begin{equation}
s_i(t)=s_i(0)q(t),
\qquad i=1,2,
\label{eq_euler-synchronized-profile}
\end{equation}
where, before the common reaching time, $q$ satisfies
$$
\dot{q}
=
-q\,g\!\left(\ln\frac{1}{\eta q}\right),
\qquad q(0)=1.
$$
Let $T<\infty$ denote the common time of reaching $s_1=0$ and $s_2=0$.
Then $q(t)>0$ for $t\in [0,T)$, and $q(t)=0$
for $t\ge T$.
Consequently, $
|s_i(t)|\le|s_i(0)|<r_i$ for all $t\ge 0$.
We next verify continuation of the full state trajectory during
the reaching phase. From the definition~\eqref{rb_surfaces},
$
\dot{\omega}_3=-\lambda_3\omega_3+s_1(0)q(t)$,
so
\begin{equation}
\omega_3(t)
=
e^{-\lambda_3t}
\left[
\omega_3(0)
+s_1(0)\int_0^t e^{\lambda_3\tau}q(\tau)\,d\tau
\right].
\label{eq_euler-omega3-solution}
\end{equation}
In particular, \(\omega_3\) is bounded on \([0,T]\).
Furthermore, \eqref{eq_euler-initial-conditions} and positivity
of \(q\) on \([0,T)\) imply
$
\omega_3(T)\ne0$.

Define
$$
p(t)
=
\frac{s_1(t)-\lambda_3\omega_3(t)}{\gamma},
$$
so that $p(t)=\omega_1(t)\omega_2(t)$
along a closed-loop trajectory, and
introduce the function
\begin{equation}
Q(t)=\omega_1^2(t)+\kappa^2\omega_2^2(t)
=
\sqrt{s_2^2(t)+4\kappa^2p^2(t)}.
\label{eq_euler-Q}
\end{equation}
The right-hand side of~\eqref{eq_euler-Q} is a bounded continuous function on
$[0,T]$, which establishes boundedness of $\omega_1$ and
$\omega_2$ wherever the solution is defined.

For \(t<T\), \(s_2(t)\ne0\), so \(Q(t)>0\). At the common reaching
time,
\[
Q(T)
=
\frac{2\kappa\lambda_3|\omega_3(T)|}{|\gamma|}
>0.
\]
Hence, by continuity, there exists \(m>0\) such that
$
Q(t)\ge m$ for all $t\in [0,T]$.
Thus, the trajectory remains separated from \(Z\) throughout
the reaching phase. Together with the state bounds and the strict
inequalities \(|s_i(t)|<r_i\), this ensures continuation of the
closed-loop solution up to \(T\) within \(\Omega\). In particular,
the synchronized trajectories satisfy the continuation property
needed for the application of Theorem~\ref{thm_sm_reaching}; this conclusion concerns
the admissible initial conditions
\eqref{eq_euler-initial-conditions}, rather than arbitrary
trajectories in~$\Omega$.

The control torques are also bounded during reaching. Indeed,
the state bounds and \(Q(t)\ge m\) imply boundedness of
\(B^{-1}(\omega(t))\) and \(A(\omega(t))\). Continuity of $G_i$
then gives $\sup_{0\le t\le T}
\left\|u(t)\right\|<\infty$ for the controls generated by~\eqref{eq_euler-controller}.

At $t=T$, both sliding variables vanish, while
$\omega_3(T)\ne0$. Therefore, the trajectory reaches
${\mathcal S}\setminus Z$, where the feedback remains well defined.
The scalar dynamics preserve \(s_1=s_2=0\), and the subsequent
motion satisfies
$$
\omega_3(t)
=
\omega_3(T)e^{-\lambda_3(t-T)},
\quad t\ge T.
$$
The sliding constraints then imply
$$
|\omega_i(t)|
=
|\omega_i(T)|e^{-\lambda_3(t-T)/2},
\quad t\ge T,\;i=1,2.
$$
Consequently, $\omega(t)\to 0$ as $t\to\infty$.
\begin{figure*}
    \includegraphics[width=1\linewidth]{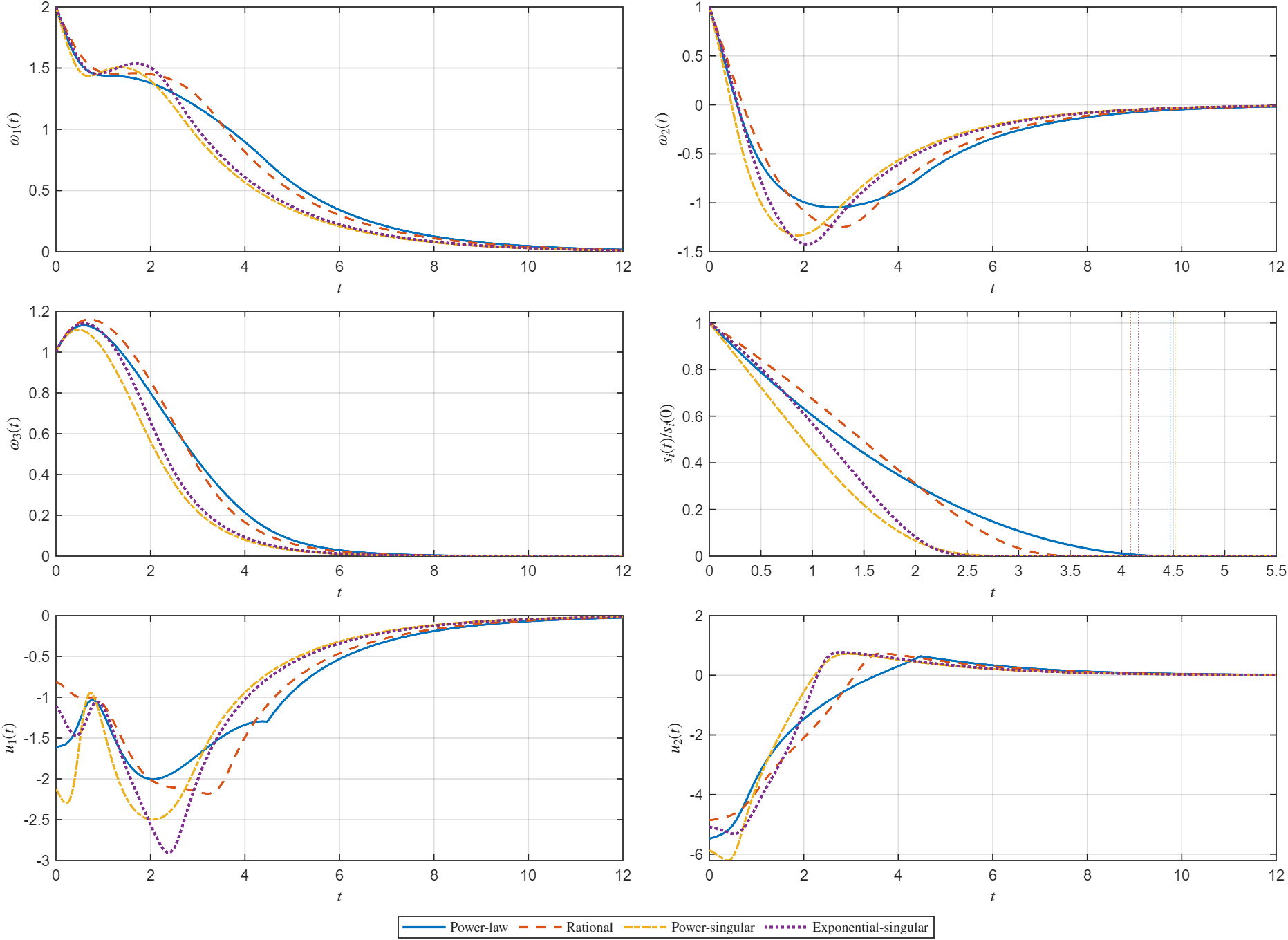}
    \caption{Time plots of the angular velocities, normalized sliding variables, and control torques for system~\eqref{rb_system} with controller~\eqref{eq_euler-controller}: power-law (blue), rational (orange), power-singular (yellow), and exponential-singular (purple) finite-time reaching laws. The vertical lines indicate the corresponding theoretical common reaching times.}\label{fig_euler}
    \end{figure*}

Since \(\omega_3(t)\ne0\) for every finite \(t\ge T\), the
trajectory does not encounter \(Z\) at any finite time after
reaching. It first reaches the sliding curve at a nonzero point
and then converges asymptotically to the origin along that curve.

Finally, the loss of rank of $B(\omega)$ at the origin does not
cause the equivalent control to diverge along the sliding motion.
On ${\mathcal S}\setminus\{0\}$, we have
$G_1=G_2=0$ in~\eqref{G_i}, and the magnitudes of $\omega_1$
and $\omega_2$ are of order $O\left(\sqrt{|\omega_3|}\right)$.
The entries of $B^{-1}(\omega)$ are
$O(|\omega_3|^{-1/2})$, while the first and second components
of \(A\) are \(O(|\omega_3|)\) and \(O(|\omega_3|^2)\),
respectively. Hence, the equivalent controls $u_{\mathrm{eq},1}$ and $u_{\mathrm{eq},2}$ are of order
$O\left(\sqrt{|\omega_3|}\right)$
as
$\omega_3\to0$.
Thus, the control torques remain bounded during reaching and
tend to zero during the subsequent motion along the sliding curve.

For the numerical simulations, we set $J_1=3$, $J_2=2$, $J_3=4$, $\lambda_3=1$, $\kappa=1$, and $\eta=0.8$, with $\omega(0)=(2,1,1)^\top$. The four finite-time convergence laws considered in the preceding scalar example are used with $T_\phi=5$, $\alpha=0.5$, and $q=2$. Figure~\ref{fig_euler} shows the numerical solutions of the corresponding closed-loop systems. Both sliding variables reach zero simultaneously, while the angular velocities subsequently converge asymptotically to the origin and the control torques tend to zero.

\begin{remark}\label{rem_IC_body}
The conditions~\eqref{eq_euler-initial-conditions} describe a sufficient class of initial conditions for synchronized reaching at a nonzero point of $\mathcal S$.
Their violation does not imply the absence of convergence.
If $s_1(0)s_2(0)\ne0$ but $\omega_3(0)s_1(0)<0$, the synchronized construction remains applicable.
If either sliding variable initially vanishes, the initialization $r_i=|s_i(0)|/\eta$ in~\eqref{initializations} is not applicable to that control channel. Instead, its parameter $r_i>0$ should be chosen independently. Under the assumed decoupled scalar dynamics~\eqref{s_splitted}, the initially vanishing sliding variable remains zero, while the other evolves according to its prescribed convergence law. The synchronized-reaching argument must then be replaced by a separate check that the resulting trajectory avoids $Z$.
If both sliding variables initially vanish and $\omega(0)\ne0$, the trajectory already lies on ${\mathcal S}\setminus Z$, and the equivalent control produces the prescribed asymptotic motion toward the origin.
\end{remark}

\section{Conclusion}\label{sec_conclusion}
This work develops a {\em unified framework} for designing dynamics with {\em prescribed convergence behavior} toward an equilibrium, including {\em finite-time} convergence as well as {\em hyperexponential}, {\em exponential}, and {\em subexponential} decay.
The proposed framework is based on a  {\em scalar autonomous equation} expressed in {\em logarithmic coordinates} and substantially extends the specific logarithmic-power convergence law introduced in our earlier brief paper~\cite{grushkovskaya2026hyperexponential} for practical hyperexponential stabilization of nonholonomic systems.

A principal contribution of this work is the reversal of the conventional analysis procedure. The desired convergence profile is specified {\em a priori} through a time-dependent exponent (TDE) function, from which the corresponding {\em autonomous} dynamics are systematically constructed. This construction yields explicit solution representations and characterizations of convergence rates and settling times, including least uniform upper bounds on settling times.

The proposed theoretical framework is applicable to the design of nonlinear feedback laws with prescribed stabilization and reaching properties, as shown in Sections~\ref{sec_stabilization}--\ref{sec_sliding}.
In Lyapunov-based stabilization, the resulting scalar dynamics serve as a {\em comparison equation}, whereas in the sliding mode application, the prescribed scalar law is realized {\em exactly} by the magnitude of the sliding variable. Numerical simulations illustrate the theoretical results and the flexibility of the proposed approach in shaping the transient behavior of closed-loop systems.

As discussed in Remark~\ref{rem_CLF}, the proposed feedback design based on control Lyapunov functions does not explicitly incorporate the small control property. Consequently, standard arguments for establishing feedback continuity at the equilibrium do not directly apply in the general setting. Nevertheless, {\em feedback regularity} at the equilibrium is examined directly in the case studies presented in this paper. Establishing general conditions that ensure such regularity while implementing the prescribed convergence characteristics remains a topic for future research.

\section*{Statements and Declarations}

\subsection*{Funding}
The second author gratefully acknowledges the funding by the European Regional Development Fund (ERDF) within the programme Research and Innovation - Grant Number ZS/2023/12/182138.

\subsection*{Competing Interests}
The authors declare that they have no competing interests.

\subsection*{Ethics Approval and Consent to Participate}
Not applicable.

\subsection*{Consent for Publication}
Not applicable.

\subsection*{Data Availability}
No experimental data were used in this study. The numerical results can be reproduced using the equations, parameters, and initial conditions provided in the manuscript and the corresponding simulation codes.

\subsection*{Materials Availability}
Not applicable.

\subsection*{Code Availability}
The MATLAB codes used to generate the numerical results are available from the corresponding author upon reasonable request.

\subsection*{Author Contributions}
The conceptualization of the logarithmic representation of the comparison differential equations to account for different convergence behaviors was formulated by A.Z. and V.G. The first draft was written by V.G., with substantial subsequent contributions from both authors. Both authors read and approved the final manuscript.

\subsection*{AI Use Declaration}
ChatGPT (OpenAI) was used as an auxiliary tool during manuscript preparation, including language editing, mathematical consistency checks, and assistance with numerical codes and graphical presentation. The authors take full responsibility for the scientific content of the manuscript.
\bibliography{biblio_decay}

@article{grushkovskaya2026hyperexponential,
  title={Hyperexponential Stabilization of Nonholonomic Systems by Oscillating Controls},
  author={Grushkovskaya, Victoria and Hrani{\v{c}}kov{\'a}, Mark{\'e}ta and Zuyev, Alexander},
  journal={arXiv preprint arXiv:2611.15324},
  year={2026},
  doi={10.48550/arXiv.2611.15324}
}

@article{labbadi2026hyperexponential,
  title={On Hyperexponential Stabilization of Perturbed Unicycle Dynamics},
  author={Labbadi, Moussa and Efimov, Denis},
  journal={International Journal of Robust and Nonlinear Control},
  volume={36},
  number={3},
  pages={1477--1486},
  year={2026},
  publisher={Wiley Online Library},
  doi={https://doi.org/10.1002/rnc.70213}
}

@article{jammazi2024logarithmic,
  title={On the Logarithmic Stability Estimates of Non-autonomous Systems: Applications to Control Systems},
  author={Jammazi, Chaker and Bouamaied, Ghada and Boutayeb, Mohamed},
  journal={Qualitative Theory of Dynamical systems},
  volume={23},
  number={4},
  pages={186},
  year={2024},
  publisher={Springer},
  doi={10.1007/s12346-024-01040-w}
}

@article{sontag1989universal,
  title={A ‘universal’ construction of {A}rtstein's theorem on nonlinear stabilization},
  author={Sontag, Eduardo D},
  journal={Systems \& Control Letters},
  volume={13},
  number={2},
  pages={117--123},
  year={1989},
  publisher={Elsevier},
  doi={10.1016/0167-6911(89)90028-5}
}

@article{zuyev2000stabilization,
  title={Stabilization of non-autonomous systems with respect to a part of variables by means of control {L}yapunov functions},
  author={Zuyev, AL},
  journal={Journal of Automation and Information Sciences},
  volume={32},
  number={10},
  pages={18--25},
  year={2000},
  doi={10.1615/JAutomatInfScien.v32.i10.30}
}

@article{grushkovskaya2013asymptotic,
  title={Asymptotic behavior of solutions of a nonlinear system in the critical case of $q$ pairs of purely imaginary eigenvalues},
  author={Grushkovskaya, V and Zuyev, A},
  journal={Nonlinear Analysis: Theory, Methods \& Applications},
  volume={80},
  pages={156--178},
  year={2013},
  publisher={Elsevier},
  doi={10.1016/j.na.2012.10.007}
}

@inproceedings{zuyev2001partial,
  title={On partial stabilization of nonlinear autonomous systems: Sufficient conditions and examples},
  author={Zuyev, A},
  booktitle={2001 European Control Conference (ECC)},
  pages={1918--1922},
  year={2001},
  doi={10.23919/ECC.2001.7076202}
}

@article{korobov1980general,
 author={Korobov, V},
  title={A general approach to the solution of the bounded control synthesis problem in a controllability problem},
  journal={Mathematics of the USSR-Sbornik},
  volume={37},
  number={4},
  pages={535--557},
  year={1980},
  doi={10.1070/SM1980v037n04ABEH002094}
}

@article{BhatBernstein2000,
  author  = {Bhat, Sanjay P. and Bernstein, Dennis S.},
  title   = {Finite-Time Stability of Continuous Autonomous Systems},
  journal = {SIAM Journal on Control and Optimization},
  volume  = {38},
  number  = {3},
  pages   = {751--766},
  year    = {2000},
  doi     = {10.1137/S0363012997321358}
}

@book{filippov1964differential,
  title     = {Differential Equations with Discontinuous Righthand Sides},
  author    = {Filippov, Aleksei Fedorovich},
  year      = {1988},
  publisher = {Kluwer Academic Publishers},
  address   = {Dordrecht},
  doi       = {10.1007/978-94-015-7793-9}
}

@article{Polyakov2012,
  author  = {Polyakov, Andrey},
  title   = {Nonlinear Feedback Design for Fixed-Time Stabilization of Linear Control Systems},
  journal = {IEEE Transactions on Automatic Control},
  volume  = {57},
  number  = {8},
  pages   = {2106--2110},
  year    = {2012},
  doi     = {10.1109/TAC.2011.2179869}
}

@article{PolyakovEfimovPerruquetti2015,
  author  = {Polyakov, Andrey and Efimov, Denis and Perruquetti, Wilfrid},
  title   = {Finite-Time and Fixed-Time Stabilization: Implicit {L}yapunov Function Approach},
  journal = {Automatica},
  volume  = {51},
  pages   = {332--340},
  year    = {2015},
  doi     = {10.1016/j.automatica.2014.10.082}
}

@article{ZimenkoEfimovPolyakov2025,
  author  = {Zimenko, Konstantin and Efimov, Denis and Polyakov, Andrey},
  title   = {On Hyperexponential Stability and Stabilization},
  journal = {Automatica},
  volume  = {173},
  pages   = {112078},
  year    = {2025},
  doi     = {10.1016/j.automatica.2024.112078}
}

@article{ZimenkoPolyakovEfimovPerruquetti2020,
  author  = {Zimenko, Konstantin and Polyakov, Andrey and Efimov, Denis and Perruquetti, Wilfrid},
  title   = {On Simple Scheme of Finite/Fixed-Time Control Design},
  journal = {International Journal of Control},
  volume  = {93},
  number  = {6},
  pages   = {1353--1361},
  year    = {2020},
  doi     = {10.1080/00207179.2018.1506889}
}

@article{LopezRamirezEtAl2018,
  author  = {Lopez-Ramirez, Francisco and Efimov, Denis and Polyakov, Andrey and Perruquetti, Wilfrid},
  title   = {Fixed-Time Output Stabilization and Fixed-Time Estimation of a Chain of Integrators},
  journal = {International Journal of Robust and Nonlinear Control},
  volume  = {28},
  number  = {16},
  pages   = {4647--4665},
  year    = {2018},
  doi     = {10.1002/rnc.4275}
}

@book{Utkin1992,
  author    = {Utkin, Vadim I.},
  title     = {Sliding Modes in Control and Optimization},
  series    = {Communications and Control Engineering},
  publisher = {Springer},
  address   = {Berlin, Heidelberg},
  year      = {1992},
  doi       = {10.1007/978-3-642-84379-2}
}

@book{EdwardsSpurgeon1998,
  author    = {Edwards, Christopher and Spurgeon, Sarah K.},
  title     = {Sliding Mode Control: Theory and Applications},
  series    = {Series in Systems and Control},
  publisher = {Taylor \& Francis},
  address   = {London},
  year      = {1998}
}

@article{GaoHung1993,
  author  = {Gao, Wei-Bing and Hung, James C.},
  title   = {Variable Structure Control of Nonlinear Systems: A New Approach},
  journal = {IEEE Transactions on Industrial Electronics},
  volume  = {40},
  number  = {1},
  pages   = {45--55},
  year    = {1993},
  doi     = {10.1109/41.184820}
}

@inproceedings{Latosinski2017,
  author    = {Latosi{\'n}ski, Pawe{\l}},
  title     = {Sliding Mode Control Based on the Reaching Law Approach---A Brief Survey},
  booktitle = {2017 22nd International Conference on Methods and Models in Automation and Robotics (MMAR)},
  pages     = {519--524},
  year      = {2017},
  doi       = {10.1109/MMAR.2017.8046882}
}

@article{YuMan2002,
  author  = {Yu, Xinghuo and Man, Zhihong},
  title   = {Fast Terminal Sliding-Mode Control Design for Nonlinear Dynamical Systems},
  journal = {IEEE Transactions on Circuits and Systems I: Fundamental Theory and Applications},
  volume  = {49},
  number  = {2},
  pages   = {261--264},
  year    = {2002},
  doi     = {10.1109/81.983876}
}

@article{FengYuMan2002,
  author  = {Feng, Yong and Yu, Xinghuo and Man, Zhihong},
  title   = {Non-Singular Terminal Sliding Mode Control of Rigid Manipulators},
  journal = {Automatica},
  volume  = {38},
  number  = {12},
  pages   = {2159--2167},
  year    = {2002},
  doi     = {10.1016/S0005-1098(02)00147-4}
}

@article{CruzAncona2023,
  author  = {Cruz-Ancona, Christopher D. and Fridman, Leonid and Obeid, Hussein and Laghrouche, Salah and P{\'e}rez-Pinacho, Claudia A.},
  title   = {A Uniform Reaching Phase Strategy in Adaptive Sliding Mode Control},
  journal = {Automatica},
  volume  = {150},
  pages   = {110854},
  year    = {2023},
  doi     = {10.1016/j.automatica.2023.110854}
}

@inproceedings{Reyhanoglu1996,
  author    = {Reyhanoglu, Mahmut},
  title     = {Discontinuous Feedback Stabilization of the Angular
               Velocity of a Rigid Body with Two Control Torques},
  booktitle = {Proceedings of the 35th IEEE Conference on Decision
               and Control},
  volume    = {3},
  pages     = {2692--2694},
  year      = {1996},
  doi       = {10.1109/CDC.1996.573511}
}

@article{SanchezTorresEtAl2018,
  author  = {S{\'a}nchez-Torres, Juan Diego and G{\'o}mez-Guti{\'e}rrez, David and L{\'o}pez, Esteban and Loukianov, Alexander G.},
  title   = {A Class of Predefined-Time Stable Dynamical Systems},
  journal = {IMA Journal of Mathematical Control and Information},
  volume  = {35},
  number  = {1},
  pages   = {i1--i29},
  year    = {2018},
  doi     = {10.1093/imamci/dnx004}
}

@article{JimenezRodriguezEtAl2020,
  author  = {Jim{\'e}nez-Rodr{\'i}guez, Esteban and Mu{\~n}oz-V{\'a}zquez, Aldo Jonathan and S{\'a}nchez-Torres, Juan Diego and Defoort, Michael and Loukianov, Alexander G.},
  title   = {A {L}yapunov-Like Characterization of Predefined-Time Stability},
  journal = {IEEE Transactions on Automatic Control},
  volume  = {65},
  number  = {11},
  pages   = {4922--4927},
  year    = {2020},
  doi     = {10.1109/TAC.2020.2967555}
}

@article{WangZimenkoEfimovPolyakov2024,
  author  = {Wang, Jian and Zimenko, Konstantin and Efimov, Denis and Polyakov, Andrey},
  title   = {On Hyperexponential Stabilization of a Chain of Integrators in Continuous and Discrete Time},
  journal = {Automatica},
  volume  = {166},
  pages   = {111723},
  year    = {2024},
  doi     = {10.1016/j.automatica.2024.111723}
}

@article{ZhouShi2021,
  author  = {Zhou, Bin and Shi, Yang},
  title   = {Prescribed-Time Stabilization of a Class of Nonlinear Systems by Linear Time-Varying Feedback},
  journal = {IEEE Transactions on Automatic Control},
  volume  = {66},
  number  = {12},
  pages   = {6123--6130},
  year    = {2021},
  doi     = {10.1109/TAC.2021.3061645}
}
\end{document}